\documentclass[11pt,reqno,oneside]{amsart}

\usepackage[T1]{fontenc}
\usepackage{lmodern,amssymb}
\usepackage[a4paper,textwidth=153mm,textheight=231mm,centering]{geometry}
\usepackage[hidelinks,bookmarksnumbered]{hyperref}
\hypersetup{pdftitle={Compact Lie group actions on Calabi-Yau manifolds and on Kahler manifolds with ample canonical bundle},
  pdfauthor={Fei Han, Ping Li, Kefeng Liu, Yang Shen}}
\newtheoremstyle{mathz}{\topsep}{\topsep}{\itshape}{0pt}{\bfseries}{}{ }{\thmname{#1}\thmnumber{ #2}\thmnote{ #3}}
\theoremstyle{mathz}
\newtheorem{theorem}{Theorem}[section]
\newtheorem{lemma}[theorem]{Lemma}
\newtheorem{proposition}[theorem]{Proposition}
\newtheorem{corollary}[theorem]{Corollary}
\newtheorem{maintheorem}{Theorem}

\numberwithin{equation}{section}
\newcommand{\PP}{\mathbf P}
\newcommand{\OO}{\mathcal O}
\newcommand{\C}{\mathbb C}
\newcommand{\CC}{\mathbb C}

\newcommand{\R}{\mathbb R}
\newcommand{\Q}{\mathbb Q}
\newcommand{\Z}{\mathbb Z}
\newcommand{\Ahat}{\widehat A}
\DeclareMathOperator{\Alb}{Alb}
\DeclareMathOperator{\Pic}{Pic}
\DeclareMathOperator{\Hom}{Hom}
\DeclareMathOperator{\Sp}{Sp}
\DeclareMathOperator{\SU}{SU}

\begin{document}

\title[Compact Lie group actions on K\"ahler manifolds]{Compact Lie group actions on Calabi--Yau and canonically polarized manifolds}
\author{Fei Han}
\address[Fei Han]{Department of Mathematics, National University of Singapore,
Block S17, 10 Lower Kent Ridge Road, Singapore 119076}
\email{mathanf@nus.edu.sg}
\author{Ping Li}
\address[Ping Li]{School of Mathematical Sciences, Fudan University,
220 Handan Road, Yangpu District, Shanghai 200433, China}
\email{pinglimath@fudan.edu.cn}
\author{Kefeng Liu}
\address[Kefeng Liu]{Mathematical Sciences Research Center,
Chongqing University of Technology, Chongqing 400054, China}
\email{kefengliu@cqut.edu.cn}
\author{Yang Shen}
\address[Yang Shen]{Mathematical Sciences Research Center,
Chongqing University of Technology, Chongqing 400054, China}
\email{syliuguang2007@163.com}
\date{}
\begin{abstract}
We construct semifree circle actions on two simply connected projective
threefolds $X$ and $X_-$, one with trivial canonical bundle and holonomy $\SU(3)$, the
other with ample canonical bundle. Among simply connected projective
$n$-folds with trivial canonical bundle, examples with a nontrivial smooth
circle action exist precisely for $n=3$ and for $n\ge5$.
When the canonical bundle is ample, the corresponding range is $n\ge3$.
On a compact Ricci-flat K\"ahler manifold whose simply connected
factor has nonzero $\Ahat$-genus, the largest effective torus has dimension
$b_1$. On a projective $n$-fold of maximal Albanese dimension and Kodaira
dimension $\kappa$, an effective torus has dimension at most $2(n-\kappa)$.
Finally, we exclude effective $\SU(2)$ actions on Calabi--Yau manifolds of
complex dimension at most five and on threefolds with ample canonical bundle
under one of three sufficient conditions. On every product $X^a\times X_-^b$ with $a+b>0$,
every compact connected Lie group acting smoothly and effectively is a torus.
\end{abstract}
\maketitle
\tableofcontents

\section{Introduction}
\subsection{Circle actions}
A compact K\"ahler manifold whose first Chern class is negative, or whose
first Chern class vanishes and whose fundamental group is finite, carries no
holomorphic vector field other than zero. This is a consequence of the
Bochner formula for the K\"ahler--Einstein metrics of Aubin and Yau
\cite{Aubin,Yau}. Thus the identity component of its holomorphic
automorphism group is trivial. Yau asked whether a Calabi--Yau manifold
with finite fundamental group, or an algebraic manifold with negative
first Chern class, could admit a nontrivial topological action of a
compact continuous group \cite[Problem~2013013]{Problem}.

Already in complex dimension two, the Atiyah--Hirzebruch vanishing
theorem \cite{AH} rules out a nontrivial smooth circle action on a K3
surface $V$, since $V$ is spin and $\Ahat(V)=\chi(V,\OO_V)=2$.
A smooth quintic surface $S\subset\PP^3$ has ample canonical bundle
$\OO_S(1)$ and is nonspin, since its hyperplane class has
self-intersection $5$. Dessai and Wiemeler observed that every nonspin
complete intersection surface admits a nontrivial continuous circle
action \cite[Remarks~3.2(1)]{DW}. The quintic therefore admits such a
continuous action, although every smooth circle action on it is trivial by
Proposition~\ref{prop:yamabe-surface}. In this paper, we show that in both classes
considered by Yau, complex dimension three is the first in which a
nontrivial smooth circle action can occur.

To state the result, let $Q\subset\PP^5$ be a smooth quadric, and let
$Y\subset\PP^4$ and $Z\subset\PP^5$ be smooth hypersurfaces of degrees $11$
and $8$. In each of the products $\PP^3\times Q$ and $Y\times Z$ we
intersect four general divisors of bidegree $(1,1)$, and we denote the
resulting threefolds by $X$ and $X_-$.

\begin{maintheorem}\label{thm:A}
The threefolds $X$ and $X_-$ are simply connected. The canonical bundle of $X$
is trivial and its Ricci-flat K\"ahler metrics have holonomy $\SU(3)$. The
canonical bundle of $X_-$ is ample. Each of $X$ and $X_-$ admits an effective
smooth circle action which is free off three fixed surfaces and has orbit
space homeomorphic to $S^5$.

Consequently, a simply connected compact K\"ahler $n$-fold with trivial
canonical bundle and an effective smooth circle action exists if and only if
$n=3$ or $n\ge5$. A simply connected smooth projective $n$-fold with ample
canonical bundle and an effective smooth circle action exists if and only if
$n\ge3$.
\end{maintheorem}

Although the threefolds are given by equations, the circle actions are
obtained indirectly. We start from a link of three surfaces in $S^5$, which
is to be the orbit space, and build from it a six-manifold with a semifree
circle action. The linking numbers determine the cup product and the first
Pontryagin pairing of this manifold. For suitable linking numbers these
agree with the corresponding invariants of $X$ or of $X_-$, and Wall's
classification then identifies the manifolds. The genera of the fixed
surfaces may be prescribed arbitrarily, subject only to the condition that
their sum is $51$ on $X$ and $382891$ on $X_-$.
Theorem~\ref{thm:A} is proved in Section~\ref{sec:circle-examples}, where
it appears as Theorem~\ref{thm:examples} together with
Corollaries~\ref{cy-dimensions} and~\ref{ample-dimensions}. The
construction itself is carried out in Appendix~\ref{app:construction}. In
the dimensions excluded by Theorem~\ref{thm:A} the obstructions are the
Atiyah--Hirzebruch theorem \cite{AH} and, for surfaces of general type,
LeBrun's computation of the Yamabe invariant
(Proposition~\ref{prop:yamabe-surface}).

Even in dimension three there are restrictions. A simply connected
Calabi--Yau threefold with torsion-free homology and second Betti number
one admits no nontrivial circle action
(Proposition~\ref{prop:DWcircle}). This follows from a theorem of Dessai
and Wiemeler \cite{DW}.

There is an earlier route to a canonically polarized example in
dimension four. Catanese and LeBrun \cite[Theorem~7 and Corollary~13]{CL} identify the square of a
deformation of a Barlow surface with ample canonical bundle, up to diffeomorphism,
with the square of the rational surface
$\mathbf{CP}^{2}\mathbin{\#}8\,\overline{\mathbf{CP}}^{\,2}$.
A circle action on the latter surface, constructed by equivariant
connected sums, acts on the first factor of its square. In dimension three,
Theorem~\ref{thm:examples} gives semifree actions and prescribes the genera
of all three fixed surfaces.

\subsection{Torus actions}
We turn next to the size of the group that can act. A Ricci-flat K\"ahler
metric has a torus of isometries of dimension $b_1$, generated by its
parallel vector fields. It is natural to ask whether a smooth action, which
need not preserve any such metric, can have larger rank. On the threefold
$X$ of Theorem~\ref{thm:A} it does, since $b_1(X)=0$. We prove
that $b_1$ is the maximal rank whenever the simply connected factor of
a Beauville--Bogomolov cover has nonzero $\Ahat$-genus.

\begin{maintheorem}\label{thm:B}
Let $X$ be a connected compact K\"ahler manifold with vanishing real first
Chern class. Write a finite \'etale Beauville--Bogomolov cover of $X$ as
$A\times N$, with $A$ a complex torus and $N$ simply connected. If
$\Ahat(N)\ne0$, then every compact connected Lie group acting smoothly and
effectively on $X$ is a torus, and the largest dimension of such a torus is
$b_1(X)$.
\end{maintheorem}

Here $\Ahat(\mathrm{pt})=1$. The genus of $N$ is nonzero precisely when the
decomposition of $N$ has no odd-dimensional factor of full special unitary
holonomy. Consequently a simply connected compact K\"ahler manifold with trivial canonical
bundle and a nontrivial smooth circle action must have such a factor, and $X$ is
an example. A smooth quintic threefold in $\PP^4$ likewise has
$b_1=0$ and vanishing $\Ahat$-genus, but admits no nontrivial smooth
circle action \cite[Theorem~1.3]{DW}.
Theorem~\ref{thm:B} is proved in Section~\ref{sec:ricciflat},
as Theorem~\ref{thm:torusrank}.

When the canonical bundle is ample the negative K\"ahler--Einstein metric
has no parallel vector fields, and
Theorem~\ref{thm:A} shows that a circle may nevertheless act. The situation
changes when the Albanese map is large. Recall that $X$ has \emph{maximal
Albanese dimension} if its Albanese map $X\to\Alb(X)$ is generically finite
onto its image, and write $\kappa(X)$ for the Kodaira dimension of $X$.

\begin{maintheorem}\label{thm:C}
Let $X$ be a smooth connected projective $n$-fold of maximal Albanese
dimension. Every compact connected Lie group acting smoothly and effectively
on $X$ is a torus of dimension at most $2(n-\kappa(X))$. In particular, if $X$
is of general type, every smooth action of a compact Lie group on $X$ has
finite image.
\end{maintheorem}

The bound is attained by the product of an abelian variety with curves of
genus at least two. A smooth subvariety of an abelian variety has
maximal Albanese dimension. If its canonical bundle is ample,
Theorem~\ref{thm:C} therefore excludes any nontrivial smooth circle
action. The threefold $X_-$ is at the opposite extreme, since it is simply
connected. The proof of Theorem~\ref{thm:C} combines an averaging argument
with the theorem of Chen and Hacon \cite{CH} on the canonical support
locus. It is given in Section~\ref{sec:albanese}, where the result appears
as Theorem~\ref{thm:albrank}.

If the Albanese dimension is not maximal we obtain a weaker statement. Let
$Z$ be the Albanese image, of dimension $m$, and let $B$ be the identity
component of its translation stabilizer. Then every smooth circle orbit has
Albanese class in $H_1(B;\Z)$, and on a compact K\"ahler $n$-fold the rank
of an effective torus is at most $2(n-m+\dim_{\C}B)$
(Theorem~\ref{thm:albstabilizer}). On a spin manifold more can be said. A
nonzero higher $\Ahat$-genus of the Albanese map forces the orbit lattice
of every effective torus to inject, and after passing to a finite cover the
action becomes translation on a torus factor (Theorem~\ref{thm:albindex}
and Proposition~\ref{prop:alb-splitting}).

\subsection{Non-abelian actions}
Finally we consider nonabelian groups. Here the essential case is that of
$\SU(2)$. Indeed, a nonabelian compact connected Lie group has a root
subgroup with a nonzero homomorphism from $\SU(2)$: a root of its
semisimple Lie algebra gives a copy of $\mathfrak{su}(2)$, and the
inclusion integrates from the simply connected group. The image is
$\SU(2)$ or $\mathrm{SO}(3)$. It follows that if \emph{every} $\SU(2)$
action is trivial, then the effective identity component is a torus. If one
excludes only the effective $\SU(2)$ actions, a root subgroup of type
$\mathrm{SO}(3)$ remains possible.

For irreducible Calabi--Yau manifolds the index of the Dirac operator gives
the following result.

\begin{maintheorem}\label{thm:D}
Let $X$ be a simply connected compact Ricci-flat K\"ahler $n$-fold of full
holonomy $\SU(n)$. If $n$ is even or $n\equiv1\pmod4$, every smooth $\SU(2)$
action on $X$ is trivial.
\end{maintheorem}

The obstruction is the $\Ahat$-genus when $n$ is even, and Hitchin's
$\alpha$-invariant when $n\equiv1\pmod4$. Each of them prevents the
existence of a metric of positive scalar curvature, whereas a nontrivial
$\SU(2)$ action would produce such a metric by the theorem of Lawson and
Yau \cite{LawsonYau}. Theorem~\ref{thm:D} appears below as
Theorem~\ref{thm:index}. It gives no information when $n\equiv3\pmod4$, and
in particular none for the threefold $X$ of Theorem~\ref{thm:A}. In low
dimensions we can replace the index by localization in equivariant
cohomology, and then no assumption on the holonomy is needed.

\begin{maintheorem}\label{thm:E}
Let $X$ be a connected compact K\"ahler manifold with vanishing real first
Chern class. If the complex dimension of $X$ is at most five, there is no
effective smooth $\SU(2)$ action on $X$.
\end{maintheorem}

This is Theorem~\ref{thm:low}. In complex dimension six the
Beauville--Bogomolov decomposition leaves one further case, namely a
product of two simply connected Calabi--Yau threefolds on a finite cover.
For irreducible manifolds of full special unitary holonomy, the first
dimension not covered by Theorems~\ref{thm:D} and~\ref{thm:E} is seven.

When the canonical bundle is ample, the given complex structure
admits no Ricci-flat K\"ahler metric. In this case we consider threefolds.

\begin{maintheorem}\label{thm:F}
Let $X$ be a compact connected K\"ahler threefold with ample canonical bundle.
There is no effective smooth $\SU(2)$ action on $X$ if at least one of the
conditions
\[
 w_2(TX)=0,\qquad b_3(X)>2b_1(X),\qquad h^{1,0}(X)\le1
\]
holds.
\end{maintheorem}

This is Theorem~\ref{thm:ample-threefold}. The case which it leaves open is
very restricted: an effective $\SU(2)$ action would require a nonspin
threefold of irregularity at least two whose Albanese map is a pencil of
surfaces of geometric genus zero (Proposition~\ref{prop:pencil-fiber}).

For the threefolds of Theorem~\ref{thm:A} we can say more. On a product
$X^a\times X_-^b$ with $a+b>0$, every compact connected Lie group acting
smoothly and effectively is a torus, even if the action mixes the factors,
and a torus of dimension $a+b$ does act effectively
(Theorem~\ref{thm:example-products}).

\subsection{Conventions and organization}
We use \emph{Calabi--Yau} for a connected compact K\"ahler manifold
with vanishing real first Chern class. Simple connectivity, triviality
of the canonical bundle, and full special unitary holonomy are stated
where needed. A \emph{canonically polarized} manifold has ample
canonical bundle. Unless stated otherwise, actions are smooth on the underlying real
manifold and may change the complex structure. Finite symmetries
are compatible with the restrictions on the identity component.

The paper is organized as follows. In Section~\ref{sec:circle-examples} we
establish the existence of the circle actions and prove the nonexistence
results in low dimensions. Section~\ref{sec:ranks} is devoted to torus
actions: first on Ricci-flat manifolds, then on manifolds with ample
canonical bundle, and finally on spin manifolds. Section~\ref{sec:su2-cy}
deals with $\SU(2)$. The circle actions of Theorem~\ref{thm:A} are
constructed in Appendix~\ref{app:construction}.

\section{Circle actions and Yau's problem}\label{sec:circle-examples}
In this section we state the existence theorem in dimension three, deduce
from it the existence results in higher dimensions, and prove the
nonexistence results in low dimensions. The proof of the existence theorem
is long, and we defer it to Appendix~\ref{app:construction}.
\subsection{Existence in dimension three}

A circle action is \emph{semifree} if it is free off its fixed set.
The following examples give smooth semifree circle actions in both
classes of manifolds in Yau's Problem~2013013 \cite{Problem}.

\begin{theorem}\label{thm:examples}
Let $Q\subset\PP^5$ be a smooth quadric. Let $Y\subset\PP^4$ and
$Z\subset\PP^5$ be smooth hypersurfaces of degrees $11$ and $8$.
In each of the products $\PP^3\times Q$ and $Y\times Z$ intersect four
general divisors of bidegree $(1,1)$. Denote the resulting threefolds
by $X$ and $X_-$, respectively. Both are simply connected. The
canonical bundle of $X$ is trivial and each of its Ricci-flat
K\"ahler metrics has holonomy $\SU(3)$. The canonical bundle of $X_-$
is ample.

Each threefold admits an effective smooth circle action with orbit
space homeomorphic to $S^5$. Its fixed set consists of three closed
oriented surfaces. Their genera may be prescribed arbitrarily subject
to the condition that their sum is $51$ on $X$ and $382891$ on $X_-$.
The action is free on their complement.
\end{theorem}

On both threefolds every holomorphic vector field vanishes. On $X$ such a field would be parallel
by the Bochner formula, and the standard representation of $\SU(3)$
has no fixed vector. On $X_-$ the Bochner formula for the K\"ahler--Einstein
metric of negative Ricci curvature gives the same vanishing \cite{Yau}.

It is instructive to compare Theorem~\ref{thm:examples} with a result of
Dessai and Wiemeler \cite[Theorem~1.3]{DW}. They showed that a complete
intersection of complex dimension three in a single projective space which
admits a nontrivial smooth circle action is diffeomorphic to $\PP^3$ or to
a quadric. A smooth complete intersection threefold in a single
projective space has $b_2=1$ by the Lefschetz hyperplane theorem,
whereas $b_2(X)=b_2(X_-)=2$ by \S\ref{sec:threefolds}.

\subsection{Existence in other dimensions}\label{dimensions}
We now determine the dimensions in which such actions exist. In the
Calabi--Yau case it is enough to take products with $X$. In the canonically
polarized case dimension four requires a separate argument, which is based
on the $h$-cobordism theorem.

\begin{corollary}\label{cy-dimensions}
There exists a simply connected compact K\"ahler $n$-fold with trivial
canonical bundle and an effective smooth circle action if and only if
$n=3$ or $n\ge5$. In each of these dimensions one can choose a projective
manifold with a semifree action and nonempty fixed set.
\end{corollary}

\begin{proof}
In dimension three take $X$. For $m=n-3\ge2$, choose a smooth
hypersurface $Y_m\subset\PP^{m+1}$ of degree $m+2$. Lefschetz's theorem
gives $\pi_1(Y_m)=0$, and adjunction gives
$K_{Y_m}=\OO_{Y_m}(m+2-(m+2))=\OO_{Y_m}$. Thus $X\times Y_m$ is simply
connected and has trivial canonical bundle. With $u\cdot(x,y)=(u\cdot x,y)$,
the stabilizer of $(x,y)$ is the stabilizer of $x$. In particular the
action is semifree and its fixed set is $X^{S^1}\times Y_m$.

In dimensions two and four, a simply connected K\"ahler manifold
$M$ with trivial canonical bundle is spin and satisfies
$\widehat A(M)=\chi(M,\OO_M)$. Hodge decomposition and Serre duality
give $\chi(M,\OO_M)=2$ in dimension two and
$\chi(M,\OO_M)=2+h^{0,2}(M)$ in dimension four. The
Atiyah--Hirzebruch theorem \cite{AH} rules out a nontrivial circle
action in both dimensions. A smooth compact curve with trivial
canonical bundle has genus one.
\end{proof}

The same obstruction in low dimensions applies when $c_1$ vanishes
over $\R$ and the fundamental group is finite. The universal cover is
then compact and simply connected. Its Ricci-flat K\"ahler metric induces
a flat connection on the canonical bundle, so a parallel volume form
trivializes that bundle. A circle action lifts to the cover after passage
to a finite covering circle, since the lift of a full turn is a deck
transformation of finite order. A nontrivial action downstairs gives a
nontrivial action upstairs.
\begin{corollary}\label{ample-dimensions}
There exists a simply connected smooth projective $n$-fold with ample
canonical bundle and an effective smooth circle action if and only if
$n\ge3$. For $n\ge4$ one such $n$-fold is $F_2\times F_{n-2}$, where
\[
 F_m=\{z_0^{m+3}+\cdots+z_{m+1}^{m+3}=0\}\subset\PP^{m+1}.
\]
In each dimension $n\ge3$ the action can be chosen semifree with fixed
points.
\end{corollary}

\begin{proof}
For $n=3$ take $X_-$. If $m\ge2$, the Fermat hypersurface $F_m$ is
smooth, simply connected by Lefschetz's theorem, and has
$K_{F_m}=\OO_{F_m}(1)$ by adjunction. It follows that $F_2\times F_m$
is simply connected and its canonical bundle $\OO(1,1)$ is very ample.

Write $S=F_2$ and let $h$ be its hyperplane class. The normal bundle of
the quintic surface is $\OO_S(5)$, so
\[
 c(TS)=\frac{(1+h)^4}{1+5h}=1-h+11h^2,\qquad \int_Sh^2=5 .
\]
Hence $c_1^2[S]=5$, $e(S)=55$, and the signature is
$(5-2\cdot55)/3=-35$. Since $S$ is simply connected, $b_2=53$ and
$(b_2^+,b_2^-)=(9,44)$. Its integral intersection form is unimodular
by duality and odd because $h^2[S]=5$. By the classification of
indefinite unimodular forms it is isomorphic to the form of
\[
 R=9\mathbf{CP}^2\mathbin{\#}44\overline{\mathbf{CP}}{}^2 .
\]

By Wall's theorem \cite[Theorem~2]{Wall4}, the simply connected smooth
four-manifolds $S$ and $R$ bound a smooth $h$-cobordism $W$. Taking the
product with $F_m$ preserves the homotopy equivalences of both ends.
The resulting cobordism is simply connected and has real dimension
$5+2m\ge9$. The smooth $h$-cobordism theorem \cite[Theorem~1.1]{Smale} gives a
diffeomorphism $\Phi:S\times F_m\longrightarrow R\times F_m$.
Catanese and LeBrun \cite[Proposition~12 and Corollary~13]{CL} used this product argument for the square
of a deformation of a Barlow surface with ample canonical bundle.

On each summand of $R$ let $u[z_0:z_1:z_2]=[z_0:z_1:uz_2]$.
This action fixes the line $z_2=0$ and the point $[0:0:1]$. Any other
point has both $z_2\ne0$ and $(z_0,z_1)\ne(0,0)$, so it has trivial
stabilizer. At a point of the fixed line the tangent representation is
$\mathbf R^2\oplus\mathbf C$, with trivial action on the real plane
and scalar multiplication on the complex line. Reflection in either
real coordinate is an equivariant orientation-reversing map. Thus
invariant balls centered on the fixed lines can be joined along their
boundary spheres with the orientations prescribed by the connected sum.
In the fixed set this operation takes the connected sum of two
$2$-spheres. After the $52$ gluings there remains one fixed $2$-sphere
and one isolated fixed point from each of the $53$ summands. The action
$\rho$ on $R$ is free away from this set. Transporting
$\rho\times\mathrm{id}_{F_m}$ by $\Phi$ gives the required action on
$S\times F_m$, with fixed set diffeomorphic to
\[
 (S^2\times F_m)\ \sqcup\ \bigsqcup_{j=1}^{53} F_m .
\]
For $n\ge5$ there is also the product $X_-\times F_{n-3}$. Its circle
action is trivial on the displayed Fermat factor.

A curve with ample canonical bundle has genus at least two.
Every fixed point of a nontrivial smooth circle action on a closed
connected oriented surface is isolated and has index one for the
generating vector field.
The Poincar\'e--Hopf theorem then gives nonnegative Euler characteristic,
which excludes such an action on the curve.
Proposition~\ref{prop:yamabe-surface} excludes all surfaces with
ample canonical bundle.
\end{proof}
\subsection{Nonexistence in low dimensions}
It remains to prove two nonexistence statements. The first, which was used
in the proof of Corollary~\ref{ample-dimensions}, concerns surfaces of
general type. The second concerns a class of Calabi--Yau threefolds.

\begin{proposition}\label{prop:yamabe-surface}
Every smooth circle action on the underlying manifold of a compact
K\"ahler surface of general type is trivial.
\end{proposition}
\begin{proof}
Let $S$ be such a surface and $S_0$ its minimal model. LeBrun
\cite[Theorem~2]{LeBrun} computes the
Yamabe invariant of $S$ as
\[
                   Y(S)=-4\pi\sqrt{2K_{S_0}^2}<0 .
\]
For completeness, a nontrivial circle action on a closed connected
$m$-manifold, $m\ge3$, implies $Y(M)\ge0$. Choose an invariant metric
$g$ and let $V$ be the generating vector field. Give the quotient of
$(M\times S^1,g+\varepsilon^2d\theta^2)$ by the free diagonal action its
submersion metric $g_\varepsilon$ and identify the quotient with $M$.
O'Neill's formula gives a uniform sectional curvature lower bound, and
the change in the orbit direction gives
\[
 d\mathrm{vol}_{g_\varepsilon}
 =\frac{\varepsilon}{\sqrt{\varepsilon^2+|V|_g^2}}\,d\mathrm{vol}_g .
\]
The fixed set has measure zero, so the volume tends to zero. The
scalar curvature lower bound $-C$ and H\"older's inequality in
the Yamabe quotient give
$Y([g_\varepsilon])\ge-C\,\mathrm{Vol}(g_\varepsilon)^{2/m}$.
This contradicts LeBrun's formula.
\end{proof}
\begin{proposition}\label{prop:DWcircle}
Let $X$ be a simply connected compact K\"ahler $3$-fold with $K_X\simeq\OO_X$,
torsion-free integral homology and $b_2(X)=1$. Then $X$ does not carry a
smooth nontrivial circle action.
\end{proposition}
\begin{proof}
We shall verify the hypotheses of a theorem of Dessai and Wiemeler.
Since $X$ is simply connected, $H_1(X;\Z)=0$. As $H_2(X;\Z)$ is free of
rank $b_2(X)=1$, the universal coefficient theorem gives
\[ H^2(X;\Z)=\operatorname{Hom}(H_2(X;\Z),\Z)\cong\Z. \]
Let $h$ be its generator lying on the positive K\"ahler ray, so that
$\int_X h^3>0$. By Poincar\'e duality $H^4(X;\Q)\cong H_2(X;\Q)\cong\Q$,
and since $\int_X h^3\ne0$ this group is spanned by $h^2$. Hence
$p_1(TX)=\rho h^2$ for some $\rho\in\Q$.

We next determine the sign of $\rho$. Since $c_1(X)=0$ we have
$p_1=-2c_2$, so
\[
 \rho\int_X h^3=-2\int_X c_2(X)h.
\]
By Yau's theorem \cite{Yau} the class $h$ contains a Ricci-flat K\"ahler
metric. For such a metric Chern--Weil theory expresses $\int_Xc_2(X)h$ as
a positive multiple of the integral of the squared norm of the curvature
tensor \cite[Chapter~IV, (4.4.18)]{Kobayashi}, so $\int_Xc_2(X)h\ge0$. Since
$\int_Xh^3>0$, this gives $\rho\le0$.

The Euler characteristic is easily bounded. Since $K_X$ is trivial,
$h^{3,0}=1$, hence $b_3(X)\ge2h^{3,0}=2$ and
$\chi_{\rm top}(X)=4-b_3(X)<4$.

Now Dessai and Wiemeler \cite[Theorem~3.3]{DW} consider a smooth, oriented,
closed six-manifold $M$ with torsion-free homology, $b_1(M)=0$,
$H^2(M;\Z)=\langle x\rangle$, $p_1(M)=\rho\,x^2$ with $\rho\le0$, $x^3\ne0$
and $\chi(M)<4$. Their conclusion is that $M$ carries no smooth nontrivial
circle action. All these hypotheses hold for $M=X$ and $x=h$. Indeed $X$ is
a closed oriented six-manifold with torsion-free homology by assumption,
and $b_1(X)=0$ since $X$ is simply connected. The remaining conditions,
namely $H^2(X;\Z)=\langle h\rangle$, $h^3\ne0$, $p_1(X)=\rho h^2$ with
$\rho\le0$, and $\chi(X)<4$, were verified above. Hence $X$ carries no
smooth nontrivial circle action.

Every nontrivial smooth circle action has a finite kernel and induces an
effective action of the quotient circle. Thus the existence of a nontrivial
smooth circle action is equivalent to the existence of an effective one.
\end{proof}

\section{Torus actions}\label{sec:ranks}
For a connected compact manifold $X$ we write $r(X)$ for the largest dimension
of a real torus acting smoothly and effectively on $X$, and $q(X)=h^{1,0}(X)$ when
$X$ is K\"ahler.

When $c_1(X)$ vanishes over $\R$, we prove that $r(X)=b_1(X)$ if
the simply connected factor of a Beauville--Bogomolov cover has nonzero
$\Ahat$-genus (Section~\ref{sec:ricciflat}). The Albanese torus and the canonical support locus control the
orbit classes (Section~\ref{sec:albanese}). For spin manifolds, the higher
$\Ahat$-genera of the Albanese map give the obstruction (Section~\ref{sec:albspin}).
Two elementary lemmas are used throughout, and we state them first.

For a compact connected Lie group $H$ acting on $X$, evaluation at a
point gives an orbit map $H\to X$. All such orbit maps are homotopic.

\begin{lemma}\label{lem:average}
Let a compact connected Lie group $H$ act smoothly on a connected
compact manifold $M$, and let $p:M\to A$ be a smooth map to a real torus.
There are a smooth map $f\simeq p$ and a homomorphism $\tau:H\to A$
such that
\[
                          f(gx)=f(x)+\tau(g).
\]
For a circle in $H$, the winding vector of its image under $\tau$
is the image under $p_*$ of its orbit class.
\end{lemma}
\begin{proof}
Identify $A=\R^d/\Z^d$. Average the forms $p^*d\theta_j$ over $H$
with Haar measure of mass one. Every element is isotopic to the
identity, so the averaged closed forms retain the original integral
cohomology classes. Their integrals modulo $\Z$ give the coordinates
of $f$. Maps to $A$ are classified up to homotopy by these classes,
so $f\simeq p$. Invariance makes each difference $f(gx)-f(x)$
constant in $x$. These constants define $\tau$, whose restriction
to an orbit gives the asserted winding vector.
\end{proof}

\begin{lemma}\label{lem:fixed-fiber}
Let a compact group $G$ act smoothly on a connected manifold $M$.
\begin{enumerate}
\item[\textup{(a)}] If $G$ fixes an open subset of $M$ pointwise, then $G$ acts trivially on $M$.
\item[\textup{(b)}] Let $p:M\to N$ be smooth with $p\circ g=p$ for all $g\in G$.
If $G$ fixes pointwise a component of a regular fiber of $p$, then $G$ acts trivially on $M$.
\end{enumerate}
\end{lemma}
\begin{proof}
For a $G$-invariant metric, an isometry of a connected manifold that fixes a point
with identity derivative there is the identity. This gives (a). For (b), the orthogonal
complement of the fiber tangent space is mapped isomorphically by the differential
$dp$ onto the target tangent space. Since $dp\circ dg=dp$ and $dg$ is the identity
on the fiber, $dg$ is the identity on this complement as well. The derivative of the
action is therefore the identity, and the isometry is trivial.
\end{proof}

\subsection{Ricci-flat manifolds}\label{sec:ricciflat}
If $c_1(X)=0$, then Yau's theorem gives a Ricci-flat metric in every K\"ahler
class, and its parallel vector fields generate a torus of dimension $b_1(X)$.
The next theorem shows that this rank is maximal when the simply connected
factor of a Beauville--Bogomolov cover has nonzero $\Ahat$-genus.

\begin{theorem}\label{thm:torusrank}
Let $X$ be a connected compact K\"ahler manifold with real first Chern
class zero. Write a finite \'etale Beauville--Bogomolov cover as
$A\times N$ with $A$ a complex torus and $N$ simply connected.
If $\Ahat(N)\ne0$, every compact connected Lie group acting smoothly
and effectively on $X$ is a torus, and
\[
                        r(X)=b_1(X)=2q(X).
\]
Here $\Ahat(\mathrm{pt})=1$. The condition on $N$ is equivalent to
the absence of an odd-dimensional factor of full special unitary
holonomy in its decomposition.
\end{theorem}

\begin{proof}
The simply connected factor $N$ is a product of irreducible Ricci-flat
K\"ahler manifolds \cite{Beauville,Yau}. Its canonical bundle is
trivial. By Riemann--Roch, $\Ahat(N)=\chi(N,\OO_N)$, and the
holomorphic forms are parallel. A factor of full holonomy $\SU(d)$
has parallel holomorphic forms in degrees $0,d$, each of multiplicity
one. For holonomy $\Sp(k)$ they are the powers of the holomorphic
symplectic form in degrees $0,2,\ldots,2k$. Hence
\begin{equation}\label{eq:genus}
 \Ahat(N)=\prod_{\SU(d)\ {\rm factors}}\bigl(1+(-1)^d\bigr)
                   \prod_{\Sp(k)\ {\rm factors}}(k+1).
\end{equation}
A K3 factor is counted once. By taking the normal core of the covering
subgroup we may suppose the cover regular. This replaces $A$ by an
isogenous torus, since the core is a finite-index sublattice of
$\pi_1(A\times N)=\pi_1(A)$.

Let $H$ act effectively on $X$. For the regular cover
$p:\widehat X=A\times N\to X$, lifting paths starting at the identity
gives an action of the universal covering group of $H$ on $\widehat X$.
Let $D$ be the group of deck transformations of $p$, a finite group.
The kernel of the covering map to $H$ acts on $\widehat X$ through $D$.
Dividing by the subgroup of this kernel that acts trivially gives a
connected finite covering group $\widehat H$ of $H$. It acts effectively
on $\widehat X$, since an element acting trivially on $\widehat X$ acts
trivially on $X$ and so lies over the identity of $H$. The lifted group
commutes with $D$, by uniqueness of lifts along a path from the
identity. Apply Lemma~\ref{lem:average} to $\widehat H$ and the
projection $\widehat X\to A$, obtaining $f$ and $\tau$.

Every circle in $\ker\tau$ preserves $f$. The map $f$ is surjective
because it is homotopic to the projection, which has a section and hence
pulls back the top class of $A$ nontrivially. Orient $A$, take a regular
fiber $Z$, and give it the fiber orientation. The differential $df$
frames its normal bundle. In particular $Z$ is spin, since $\widehat X$
is spin. For the orientation class $\eta$ of $A$, normalized to have
integral one, its components $Z_j$ satisfy
\[
 \sum_j\Ahat(Z_j)
    =\big\langle\Ahat(T\widehat X)\,f^*\eta,[\widehat X]\big\rangle
    =\Ahat(N).
\]
Indeed $f$ is homotopic to projection and the tangent bundle of $A$ is
trivial. The circle preserves each $Z_j$. By Atiyah--Hirzebruch
\cite{AH}, it fixes pointwise any component with nonzero genus.
A zero-dimensional component is fixed by connectedness. Lemma~\ref{lem:fixed-fiber}(b) then makes the circle trivial on
$\widehat X$, which is impossible for a lifted circle subgroup.
Thus $\ker\tau$ is finite. The Lie algebra of $\widehat H$ embeds
in that of $A$, so $H$ is a torus.

The induced map on rational first homology into $H_1(A;\Q)$ has rank
$\dim H$. It agrees with the orbit homomorphism followed by projection.
Under $H_1(A;\Q)=H_1(\widehat X;\Q)$ the image is fixed by $D$,
since the lift commutes with $D$ and the orbit class is independent of
the base point. Transfer gives
$\dim_{\Q}H_1(\widehat X;\Q)^D=b_1(X)$, proving the upper bound.

For the lower bound choose a Ricci-flat K\"ahler metric on $X$
\cite{Yau}. Its harmonic real one-forms are parallel and their dual
fields are Killing. Conversely, all Killing fields are parallel by the
integrated Bochner formula. They commute, and the identity component
of the isometry group is a torus of dimension $b_1(X)$. Finally,
$b_1(X)=2q(X)$ by Hodge decomposition.
\end{proof}

In particular, a simply connected compact K\"ahler manifold with
trivial canonical bundle and a nontrivial smooth circle action has
an odd-dimensional special unitary factor. In even complex dimension
it has at least two such factors. The square of the Calabi--Yau
threefold in Theorem~\ref{thm:examples} realizes this possibility.

\subsection{Ample canonical bundle and the Albanese torus}\label{sec:albanese}
Throughout this subsection $X$ is a connected compact K\"ahler
$n$-fold. When $K_X$ is ample, $X$ is projective and of general type,
so $\kappa(X)=n$.

The arguments in this subsection use two pieces of input. The first is the
Albanese torus, which receives the orbit classes of circle actions. The second
is the canonical support locus, which shows that many of these orbit classes
must vanish. Theorem~\ref{thm:albrank} gives a sharp rank bound in maximal Albanese
dimension. In arbitrary Albanese dimension Theorem~\ref{thm:albstabilizer}
places the orbit classes in the translation stabilizer of the Albanese image.

Put $A=\Alb(X)$ and $\Lambda=H_1(X;\Z)/\mathrm{tors}$, identified
with $H_1(A;\Z)$ by the Albanese map $a$. The underlying real torus of
$\Pic^0(X)$ is $\Hom(\Lambda,U(1))$. For a character $\rho$ write
$\C_\rho$ for the unitary local system and $L_\rho$ for its
holomorphic line bundle. In these terms the canonical support locus is
\[
 V^0(K_X)=\{L\in\Pic^0(X):H^0(X,K_X\otimes L)\ne0\}.
\]
We recall that $X$ has \emph{maximal Albanese dimension} if
$\dim_{\C}a(X)=n$.

\begin{lemma}\label{lem:character}
Let $X$ be a connected compact K\"ahler manifold with a smooth
circle action, and let $v\in\Lambda$ be its orbit class.
If $H^*(X;\C_\rho)\ne0$, then $\rho(v)=1$. In particular this holds
for every $L_\rho\in V^0(K_X)$.
\end{lemma}

\begin{proof}
For the action map $\mu:S^1\times X\to X$, the restrictions to an
orbit and to $\{1\}\times X$ determine the local system on the
product. They give
\[
              \mu^*\C_\rho=\C_{\rho(v)}\boxtimes\C_\rho .
\]

When $\rho(v)\ne1$, the differential in the cellular cochain complex
of the first factor is multiplication by $\rho(v)-1$ up to sign and
the choice of generator. It is invertible. The K\"unneth formula
then gives $H^*(S^1\times X;\mu^*\C_\rho)=0$. The section
$x\mapsto(1,x)$ makes $\mu^*$ injective on cohomology with these
coefficients.

The last assertion follows from K\"ahler Hodge theory
for a unitary flat line bundle, since $H^0(X,K_X\otimes L_\rho)$ is
the $(n,0)$ summand of $H^n(X;\C_\rho)$.
\end{proof}

\begin{theorem}\label{thm:albrank}
Let $X$ be a smooth connected projective $n$-fold of maximal Albanese
dimension. Every compact connected Lie group acting smoothly and
effectively on $X$ is a torus of dimension at most $2(n-\kappa(X))$.
In particular, every smooth compact Lie group action on a variety
of general type and maximal Albanese dimension has finite image.
\end{theorem}

\begin{proof}
Let $H$ be a compact connected group acting effectively on $X$.
Apply Lemma~\ref{lem:average} to the Albanese map $a:X\to A$. Write
$a'\simeq a$ for the resulting smooth map and $\tau:H\to A$ for
the homomorphism. For a flat K\"ahler form $\Omega$ on $A$ we have
\[
              \int_X(a')^*\Omega^n=\int_Xa^*\Omega^n>0.
\]
Indeed $a^*\Omega$ is semipositive and is positive definite wherever
$a$ has complex rank $n$. Thus $da'$ is injective on a nonempty open
set. The generating vector fields of $(\ker\tau)^0$ vanish on this
set, since this subgroup preserves $a'$. Thus $(\ker\tau)^0$ fixes a
nonempty open set pointwise, and it acts trivially by
Lemma~\ref{lem:fixed-fiber}(a). Since the action is effective,
$\ker\tau$ is finite. Hence $H$ is a torus and the orbit map
$e:H_1(H;\Z)\to\Lambda$, identified with $\tau_*$, is injective.

By Chen and Hacon \cite[Theorem~1]{CH}, the irreducible components of
$V^0(K_X)$, translated to pass through the origin, generate an abelian
subvariety $P\subset\Pic^0(X)$ of dimension $q(X)-n+\kappa(X)$.
For any $v$ in the image of $e$, evaluation at $v$ is a character
of $\Pic^0(X)$. It is one on $V^0(K_X)$ by
Lemma~\ref{lem:character}, hence one on differences of points of
each component and on $P$. Thus $\operatorname{im}e$ lies in the
lattice of characters trivial on $P$, namely the continuous unitary
character lattice of $\Pic^0(X)/P$. This lattice has rank
$2q(X)-2\dim_{\C}P=2(n-\kappa(X))$. Since $e$ is injective, this
bounds the dimension of the acting torus.
\end{proof}

\begin{corollary}
A smooth subvariety of an abelian variety with ample canonical bundle
admits no nontrivial smooth circle action. The same holds for a
smooth projective variety of general type admitting a generically
finite morphism onto such a subvariety.
\end{corollary}

\begin{proof}
The morphism to the ambient abelian variety factors, up to translation,
through the Albanese map. Its rank at a general point is $\dim X$.
Apply Theorem~\ref{thm:albrank}. This includes smooth finite branched covers.
\end{proof}

The bound in Theorem~\ref{thm:albrank} is attained on $Y\times B$, where $Y$ is a product
of curves of genus at least two and $B$ is an abelian variety.
Either factor may be a point. The Kodaira dimension is $\dim_{\C}Y$,
and translations of $B$ yield an effective real torus of dimension
$2\dim_{\C}B$.

\medskip

Theorem~\ref{thm:albrank} requires maximal Albanese dimension. For a general
$X$ the orbit classes are controlled by the translation stabilizer of the
Albanese image.
Let $X$ be a connected compact K\"ahler manifold of dimension $n$.
Write $a:X\to A=\Alb(X)$, $Z=a(X)$, $m=\dim_{\C} Z$, and
\[
 B=\operatorname{Stab}_A(Z)^0
   =\{b\in A:Z+b=Z\}^0 .
\]
This is a complex subtorus. In fact translation is continuous and
$Z$ is closed, so its stabilizer is closed. If a constant real vector
field generates translations preserving $Z$, it and its complex
multiple by $i$ are tangent along the smooth locus. The holomorphic
translation flow then preserves $Z$, as in the proof below.

For a smooth action of a real torus $T$ on $X$, the orbit map of a point
induces a homomorphism $H_1(T;\Z)\to H_1(X;\Z)$ which does not depend on
the point. Its composition with $a_*:H_1(X;\Z)\to H_1(A;\Z)$ is the
\emph{Albanese orbit homomorphism}
\[
                 e:H_1(T;\Z)\longrightarrow H_1(A;\Z).
\]
By Lemma~\ref{lem:average} it coincides with $\tau_*$, where
$\tau:T\to A$ is the homomorphism attached to the Albanese map.

\begin{theorem}\label{thm:albstabilizer}
For any smooth action of a real torus $T$ on $X$, the Albanese
orbit homomorphism satisfies
\[
       e\bigl(H_1(T;\Z)\bigr)\ \subseteq\ H_1(B;\Z)
                                      \ \subseteq\ H_1(A;\Z).
\]
If $T$ acts effectively, then
\begin{equation}\label{eq:alb-general-rank}
                   \dim_{\R}T\le 2(n-m)+2\dim_{\C} B .
\end{equation}
\end{theorem}

\begin{proof}
Restrict the action to a circle and denote its Albanese orbit class
by $v\in H_1(A;\Z)$. Regard $v$ as a real translation vector on $A$
of period one. For the action map $\mu:S^1\times X\to X$ and the
positive generator $\eta\in H^1(S^1;\C)$, define $\delta$ by
\[
                \mu^*u=1\otimes u+\eta\otimes\delta u .
\]
The cup product makes $\delta$ a derivation of degree $-1$.
For an invariant holomorphic one-form $\theta$ on $A$, restriction
to an orbit gives $\delta[a^*\theta]=\theta(v)$.
For any invariant holomorphic $(m+1)$-form $\xi$ on $A$ we have
$a^*\xi=0$ by the rank of $a$. Decomposing $\xi$ into exterior
products of one-forms and applying $\delta$ gives
$[a^*(\iota_v\xi)]=0$. A holomorphic $m$-form on a compact
K\"ahler manifold injects into de Rham cohomology, so
$a^*(\iota_v\xi)=0$ as a form.

At a smooth image point $z$ attained where $a$ has complex rank $m$,
we consequently have
$\xi(v^{1,0},w_1,\ldots,w_m)=0$ for every $\xi$ and every basis
$w_1,\ldots,w_m$ of $T_z^{1,0}Z$. Linear algebra gives
$v^{1,0}\in T_z^{1,0}Z$. Such points are dense in $Z_{\rm reg}$,
so tangency holds throughout $Z_{\rm reg}$. For $z\in Z_{\rm reg}$,
the inverse image of $Z$ under the holomorphic translation orbit
$\C\to A$ through $z$ in this direction is analytic and contains
a neighborhood of zero by tangency. It is therefore all of $\C$.
Taking closures and translating by either sign of the parameter
shows that these translations preserve $Z$, including its singular
points. The real circle of $v$ lies in $B$. Applying this to each
circle in $T$ proves the lattice assertion.

Apply Lemma~\ref{lem:average} to $a$. The homomorphism $\tau:T\to A$
there satisfies $\tau_*=e$, hence $\tau(T)\subseteq B$.
For K\"ahler forms $\Omega$ on $A$ and $\omega$ on $X$, its
equivariant representative $f\simeq a$ satisfies
\[
 \int_X f^*\Omega^m\wedge\omega^{n-m}
   =\int_X a^*\Omega^m\wedge\omega^{n-m}>0 .
\]
Indeed the integrand on the right is nonnegative and is positive
where $a$ has rank $m$. Thus $df$ has real rank at least $2m$
on a nonempty open set. This set meets the principal orbit stratum.
For an effective torus action the principal stabilizer is trivial,
since it fixes the dense principal stratum. At a principal point
in this open set the $(\ker\tau)^0$-orbit has dimension $\dim\ker\tau$
and is tangent to $\ker df$. Hence $\dim\ker\tau\le2(n-m)$.
Adding $\dim_{\R}\tau(T)$ gives \eqref{eq:alb-general-rank}.
\end{proof}

There is a refinement using the canonical support locus. Let
$P\subset\Pic^0(X)$ be the complex subtorus generated by all
differences of two points in the same irreducible component of
$V^0(K_X)$, with $P=0$ if this locus is empty. To see that these
differences generate a closed complex subtorus, form the sum of
the difference sets of the finitely many components. This is an
irreducible compact analytic set containing zero, symmetric about
zero. Its successive sums stabilize as soon as their dimensions
cease to increase, by irreducibility and properness of addition.
The stabilized sum is a subgroup. Write $P^\perp\subset A$ for
the dual torus of $\Pic^0(X)/P$, embedded by duality.

\begin{corollary}\label{cor:albsupport-rank}
For every effective torus action as in Theorem~\ref{thm:albstabilizer},
\[
 \tau(T)\subseteq (B\cap P^\perp)^0,\qquad
 r(X)\le 2(n-m)+2\dim_{\C}(B\cap P^\perp)^0 .
\]
\end{corollary}
\begin{proof}
Each $v\in\operatorname{im} e$ defines a character on the underlying
real torus $\Pic^0(X)$. By Lemma~\ref{lem:character} it is trivial
on $V^0(K_X)$, and hence on $P$. The characters trivial on $P$
form the lattice $H_1(P^\perp;\Z)$. Thus $\tau(T)\subseteq P^\perp$.
Intersect with $B$ and use the same bound on $\dim\ker\tau$.
\end{proof}

\subsubsection*{Nonzero orbit classes in general type}
The next splitting shows what a nonzero orbit class forces on the manifold.
It is a smooth form of the equivariant fibering
studied by Conner and Raymond \cite{CR}. We give the construction
because the submersion on $M$ will be used below.
\begin{proposition}\label{prop:alb-splitting}
Let a real torus $T$ of positive dimension $r$ act on a closed
connected smooth manifold $M$. Suppose the orbit homomorphism
$H_1(T;\Q)\to H_1(M;\Q)$ is injective. There are a connected finite
cover $\widehat M\to M$ and a closed connected manifold $F$ with a
$T$-equivariant diffeomorphism
\[
                     \widehat M\ \cong\ T\times F.
\]
Here the lifted action is translation on the first factor.
Moreover $M$ itself admits a smooth submersion onto a real $r$-torus.
\end{proposition}
\begin{proof}
By duality over $\Q$, choose integral one-classes on $M$ whose
restrictions to an orbit give a rational basis of $H^1(T;\Q)$.
Represent them by a map $p:M\to A_0=\R^r/\Z^r$. By
Lemma~\ref{lem:average} there are $f\simeq p$ and a homomorphism
$\lambda:T\to A_0$ such that $f(tx)=\lambda(t)+f(x)$.
The map of lattices induced by $\lambda$ has full rank, so
$\lambda$ is a finite covering. On fundamental vector fields the
differential of $f$ induces $d\lambda$, an isomorphism. Thus $f$ is a
surjective submersion. Pulling back $\lambda$ by $f$ gives the finite
cover
\[
        M'=\{(x,t)\in M\times T:f(x)=\lambda(t)\}\longrightarrow M .
\]
In additive notation for $T$, its lifted action is
$s(x,t)=(sx,s+t)$. The map $(t,y)\mapsto(ty,t)$ from
$T\times f^{-1}(0)$ to $M'$ has inverse
$(x,t)\mapsto(t,(-t)x)$. Each connected component is a finite cover
of $M$ and is $T$-equivariantly diffeomorphic to $T$ times a
connected component of $f^{-1}(0)$.
\end{proof}

Consequently $\chi_{\mathrm{top}}(M)=0$. For oriented $M$, all its
Pontryagin numbers vanish as well. Indeed the tangent bundle of the
product is stably pulled back from $F$, and characteristic numbers
multiply by the degree of the cover. Also $\pi_1(M)$ has a
finite-index subgroup isomorphic to $\Z^r\times\pi_1(F)$.
Pullback by $f$ gives $r$ pointwise independent closed real one-forms
on $M$. When $M$ is complex, the finite cover inherits its complex
structure from $M$ and the covering map is \'etale. The product
identification just proved is a smooth one.

\begin{corollary}\label{cor:general-type-orbits}
Let $X$ be a smooth projective threefold of general type. For every
smooth torus action the orbit homomorphism
$H_1(T;\Q)\to H_1(X;\Q)$ is zero. Hence, with $m=\dim_{\C}a(X)$,
\[
                         r(X)\le 2(3-m).
\]
\end{corollary}
\begin{proof}
A nonzero orbit homomorphism would be nonzero on some circle
subgroup. Applying Proposition~\ref{prop:alb-splitting} to that
circle gives a nowhere-vanishing closed real one-form on $X$.
For smooth projective threefolds, Hao and Schreieder \cite[Theorem~1.1]{HS} show
that this implies the existence of a nowhere-vanishing holomorphic
one-form. Yet every holomorphic one-form on a smooth projective
threefold of general type has a zero by Luo and Zhang \cite{LZ}.
Popa and Schnell proved the corresponding statement in all dimensions
\cite[Theorem~2.1]{PS}.
The contradiction proves the first assertion. In the proof of
Theorem~\ref{thm:albstabilizer} we may therefore put $\tau(T)=0$,
giving the rank bound.
\end{proof}

\subsection{Spin case: higher \texorpdfstring{$\Ahat$}{A-hat}-genera over the Albanese torus}\label{sec:albspin}
For a connected compact K\"ahler manifold $X$ with Albanese map $a:X\to A$,
consider the total rational homology class
\[
        \mathcal I_a(X)=a_*\bigl(\Ahat(TX)\cap[X]\bigr)\in H_*(A;\Q).
\]
Pairing its homogeneous components with classes on $A$ gives the
higher $\Ahat$-genera associated with $a$. The following argument is
the torus-target case of the higher-genus obstruction of Browder and
Hsiang \cite[Theorem~(1.7)]{BH}. The rational class $\mathcal I_a(X)$ is defined for every closed oriented
manifold with a map to a torus. If $X$ is spin, a normally framed regular
fiber inherits a spin structure. We use this structure to apply the
Atiyah--Hirzebruch vanishing theorem on the fiber.

\begin{theorem}\label{thm:albindex}
Let $X$ be a spin compact connected K\"ahler manifold with Albanese map
$a:X\to A$. If $\mathcal I_a(X)\ne0$, the Albanese orbit homomorphism of every
effective smooth torus action $T\curvearrowright X$ is injective on
$H_1(T;\Z)$. Every compact connected Lie group acting smoothly and effectively
on $X$ is a torus. With $B$ and $P$ as in Corollary~\ref{cor:albsupport-rank},
\[
                     r(X)\le 2\dim_{\C}(B\cap P^\perp)^0 .
\]
If this intersection is finite, every smooth compact Lie group
action on $X$ has finite image.
\end{theorem}

\begin{proof}
Let a compact connected Lie group $H$ act effectively, and apply Lemma~\ref{lem:average} to $a$.
Write $f\simeq a$ for the resulting map and $\tau:H\to A$ for its
translation homomorphism. If $\ker\tau$ has positive dimension,
choose a circle $S$ in it. Then $f$ is $S$-invariant. The cohomology
of the real torus $A$ is an exterior algebra on integral one-classes.
Since $\mathcal I_a(X)\ne0$, some exterior monomial from an integral
basis pairs nontrivially with it. Thus there is a projection of real
tori $p:A\to T^s$ with
\[
 \big\langle \Ahat(TX)(p f)^*\eta,[X]\big\rangle\ne0,
 \qquad \int_{T^s}\eta=1,\quad \eta\in H^s(T^s;\Z).
\]
We include $s=0$. The nonzero pairing makes $p f$ surjective, since
the orientation class restricts to zero on a punctured torus for
$s>0$. Let $W$ be a regular fiber, oriented and normally framed by
$d(p f)$. The spin structure of $X$ induces one on $W$. The sum of
the $\Ahat$-genera of its components equals the displayed pairing,
by the normal framing and Poincar\'e duality. The circle $S$ preserves
each component. It fixes pointwise a component with nonzero genus by
Atiyah--Hirzebruch \cite{AH}, also when the component is a point.
Lemma~\ref{lem:fixed-fiber}(b) then
forces $S$ to fix all of $X$, contradicting effectiveness.

Hence $\ker\tau$ is finite. The Lie algebra of $H$ is abelian, so
$H$ is a torus, and $\tau$ is an isogeny onto its image. Its map on
integral first homology, which is the Albanese orbit homomorphism,
is injective. Corollary~\ref{cor:albsupport-rank} places its image torus
in $(B\cap P^\perp)^0$. This bounds the dimension of $H$ and proves the
finite-image assertion upon passage to the effective identity component.
\end{proof}

\begin{corollary}\label{cor:alb-fiber-index}
With $X$ spin as above, let $m=\dim_{\C}a(X)$. If the sum of the $\Ahat$-genera of the
components of a general smooth fiber of $X\to a(X)$ is nonzero, then
Theorem~\ref{thm:albindex} applies.
\end{corollary}

\begin{proof}
Write $Z=a(X)$ with its reduced structure, $b:X\to Z$ and $i:Z\to A$,
and put $d=2\dim_{\C}X-2m$. Write $\Ahat_d$ for the component of
real cohomological degree $d$, setting it to zero when $4\nmid d$.
The compact irreducible analytic space $Z$ has top rational homology
generated by its complex fundamental class. Therefore
\[
     b_*\bigl(\Ahat_d(TX)\cap[X]\bigr)=c[Z].
\]
Over a small ball about a regular value in $Z_{\rm reg}$, the map is
a proper submersion. Pair the equality with an orientation form of
integral one supported in this ball, or equivalently pass to local
homology there. Integration along the fiber gives
$c=\sum_{F}\Ahat(F)$, since each fiber component $F$ has trivial
normal bundle. For a K\"ahler form $\Omega$ on $A$ we have
$\langle\Omega^m,i_*[Z]\rangle>0$. The component of $\mathcal I_a(X)$
in degree $2m$ is consequently nonzero.
\end{proof}

For the spin threefold, Corollary~\ref{cor:general-type-orbits} and
Theorem~\ref{thm:albindex} combine. If $X$ is a spin smooth projective
threefold of general type with $\mathcal I_a(X)\ne0$, the orbit homomorphism
vanishes by Corollary~\ref{cor:general-type-orbits}. Theorem~\ref{thm:albindex}
then makes the induced map $e$ injective on $H_1(T;\Z)$ for every effective
torus, so $H_1(T;\Z)=0$. Hence every smooth compact Lie group action on $X$
has finite image.

For example, let $S\subset\mathbb P^3$ be a smooth sextic surface and
let $C$ be a curve of genus two. The threefold $X=S\times C$ has
ample canonical bundle. It is spin since $K_S=\OO_S(2)$ and $C$ is
an oriented surface. Lefschetz gives $H_1(S;\Z)=0$, so the Albanese
map is projection onto $C$ followed by its Abel--Jacobi embedding.
Its image has finite translation stabilizer, since translations
preserving the curve act faithfully on it and $\operatorname{Aut}(C)$
is finite. If $h=c_1(\OO_S(1))$, then
\[
 p_1(TS)=(4-6^2)h^2=-32h^2,\qquad
 \int_S h^2=6,\qquad \Ahat(S)=-\frac1{24}\int_Sp_1(TS)=8 .
\]
By Corollary~\ref{cor:alb-fiber-index}, Theorem~\ref{thm:albindex}
applies to $S\times C$. It excludes every nontrivial smooth circle
action, including an action that mixes the two factors.

\section{Non-abelian actions}\label{sec:su2-cy}
Throughout this section $G=\mathrm{SU}(2)$, and $T=\{\operatorname{diag}(z,\bar z):|z|=1\}$
is its maximal circle. We distinguish an effective $G$-action from an action whose
kernel is the centre. Both are controlled by the same index obstruction, which we
prove first.

\subsection{The index obstruction and tools}
We begin with manifolds of full holonomy, for which the Dirac operator
gives the obstruction directly. The lemmas which follow concern equivariant
cohomology, and they will be used in the localization arguments of the
later subsections.

\begin{theorem}\label{thm:index}
Let \(X\) be a simply connected compact Ricci-flat K\"ahler \(n\)-fold
of full holonomy \(\mathrm{SU}(n)\). If \(n\) is even or
\(n\equiv1\pmod4\), every smooth \(G\)-action on \(X\) is trivial.
\end{theorem}

\begin{proof}
The parallel volume form gives the spin structure with trivial
half-canonical line. The Dirac operator for the Ricci-flat metric is
\(\sqrt{2}(\bar\partial+\bar\partial^*)\), and its positive kernel
consists of harmonic \((0,q)\)-forms of even degree.
By the Bochner formula and full holonomy, only the constants and the
top antiholomorphic form contribute to the spinor kernel.
For even \(n\) the complex index is \(\widehat A(X)=2\).
For \(n\equiv1\pmod4\), the real index in dimension \(8k+2\) is
\(\alpha(X)=\dim_{\mathbb C}\ker D^+\bmod2=1\) \cite[p.~41, Remark~(1)]{Hitchin}.
Each index obstructs a metric of positive scalar curvature by the
Schr\"odinger--Lichnerowicz formula. A nontrivial \(G\)-action would
give an effective action of \(G\) or \(\mathrm{SO}(3)\), hence a metric
of positive scalar curvature by Lawson and Yau \cite{LawsonYau}.
\end{proof}

The next lemma extends the obstruction to products with a torus.

\begin{lemma}\label{lem:torus}
Let \(N\) be a closed connected spin manifold with
\(\alpha(N)\ne0\) for its given spin structure, or let \(N\) be a point. Every smooth \(G\)-action
on \(N\times T^m\) is trivial.
\end{lemma}

\begin{proof}
When \(m=0\) apply the scalar curvature obstruction above.
For \(m>0\), average the pulled-back coordinate one-forms of \(T^m\)
over \(G\) and integrate them modulo \(\mathbb Z\), as in
Lemma~\ref{lem:average}. The resulting map \(f:N\times T^m\to T^m\)
is homotopic to projection. The differences \(f(gx)-f(x)\) define a
homomorphism from \(G\) to \(T^m\). It vanishes because \(G\) is
equal to its commutator subgroup. Thus \(f\) is invariant.
The projection has a section, so \(f\) pulls back the top class
of \(T^m\) nontrivially and is surjective. Fix a regular value \(y\).
Transversality applied to a homotopy from
\(f\) to projection, relative to both ends, gives a bordism between
\(f^{-1}(y)\) and \(N\). Give \(T^m\) the spin structure of its
translation-invariant framing and \(N\times T^m\) the product spin
structure. With the normal framings supplied by the maps to \(T^m\)
this is a spin bordism, and the spin structure induced on \(N\) is the
given one.
Index additivity gives a component of \(f^{-1}(y)\) of nonzero
real index. An action on that component must be trivial by Lawson--Yau
and the spin obstruction. A zero-dimensional component is fixed by
connectedness. Thus \(G\) fixes pointwise a component of a regular
fiber of the invariant map \(f\), and Lemma~\ref{lem:fixed-fiber}(b)
shows that the \(G\)-action on the product is trivial.
\end{proof}
Write \(M_G=EG\times_G M\) and \(\pi:M_G\to BG\). With real or
rational coefficients, \(H^*(BG)=\mathbb K[u]\),
\(H^*(BT)=\mathbb K[t]\), where \(\deg u=4\), \(\deg t=2\), and we
choose \(u|_{BT}=t^2\).
\begin{lemma}\label{lem:lifts}
For a smooth \(G\)-action on a closed connected oriented manifold
\(M\), classes of degrees one and two have unique equivariant lifts
over \(\mathbb K=\mathbb R\) or \(\mathbb Q\). The kernel of restriction
from equivariant to ordinary cohomology in degree four is the image
of \(\pi^*:H^4(BG)\to H_G^4(M)\).
If \(\dim M=2n\) and \(\int_M\omega^n\ne0\) for a real degree-two
class, \(\pi^*\) is injective and all degree-three classes lift.
\end{lemma}

\begin{proof}
In the Borel spectral sequence the first positive base degree is
four. This proves the assertions through degree two and the kernel
statement in degree four. A rational degree-two class with nonzero
top power exists whenever a real one does, by density. Choose such
a class over the coefficient field in use. Integration along the
fiber gives
\[
 \pi_!(\widetilde\omega^{\,n}\pi^*v)
      =\left(\int_M\omega^n\right)v .
\]
It follows that \(\pi^*\) is injective. The only possible differential
on an ordinary three-class is \(d_4\) into \(H^4(BG)\), which
therefore vanishes.
\end{proof}
If \(F\) is a component of \(M^T\), the restriction of the lift of
\(x\in H^2(M;\mathbb R)\) has the form
\(x|_F+\lambda_F(x)t\). The coefficient \(\lambda_F(x)\) is a
linear functional of \(x\). The next lemma shows that on a
four-dimensional factor these weights can be made to vanish.

\begin{lemma}\label{lem:surface-weight}
Suppose \(M=S\times P\) is a product of closed connected oriented
manifolds and \(\dim S=4,\ b_2(S)\ge3\).
For any smooth \(G\)-action on \(M\), there is an
\(h\in H^2(S;\mathbb R)\) with \(\int_S h^2\ne0\) whose pulled-back
equivariant lift has weight zero on every component of \(M^T\).
\end{lemma}

\begin{proof}
If the fixed set is empty, choose any class of nonzero square.
Otherwise let \(Q\) be the intersection form on \(V=H^2(S;\mathbb R)\)
and \(s\) the orientation class of integral one. Use the same letters
for pullbacks to \(M\). For \(z\in V\) with \(Q(z,z)\ne0\), put
\(\widetilde s=\widetilde z^2/Q(z,z)\). The relation \(xy=Q(x,y)s\)
and Lemma~\ref{lem:lifts} yield
\[
 \widetilde x\,\widetilde y
     =Q(x,y)\widetilde s+C(x,y)\pi^*u .
\]
Here one can choose a bilinear form \(C\) by a linear splitting on
the image of \(\pi^*\). At a point of \(F\subset M^T\), write the
value of \(\widetilde s\) as \(v_Ft^2\). Taking the difference
between evaluations at two components gives
\[
 \lambda_F\otimes\lambda_F-\lambda_{F'}\otimes\lambda_{F'}
       =(v_F-v_{F'})Q
 \quad\hbox{on }V .
\]
The form on the left has rank at most two, whereas \(Q\) has rank at
least three. Thus the weight functionals on \(V\) are the same up to
sign. Their common kernel has codimension at most one. For a
nondegenerate form of rank \(b\ge3\), an isotropic subspace has
dimension at most \(b/2<b-1\). The common kernel consequently
contains an element of nonzero square.
\end{proof}

On a spin manifold the fixed components of $T$ which are not fixed by $G$
have large codimension.

\begin{lemma}\label{lem:codim}
Let \(G\) act effectively on a connected spin manifold \(M\).
If a component \(F\) of \(M^T\) contains a point outside \(M^G\),
then its real codimension is at least six.
\end{lemma}

\begin{proof}
At such a point \(p\) the stabilizer has identity component \(T\).
The tangent plane to the orbit is the root plane
\(\mathfrak{su}(2)/\mathfrak t\), of weight two. The central
involution fixes \(p\) and acts nontrivially on \(T_pM\), since an
isometry with identity first jet is the identity.
Thus there is a rotation plane of odd weight. The action of the
simply connected group \(G\) lifts to the spin structure. A full turn
in planes of weights \(w_j\) contributes \((-1)^{\sum w_j}\)
on spin frames. This sign must be \(+1\), so there are at least two
odd-weight planes. Together with the root plane these account for
six real normal directions.
\end{proof}
\subsection{Calabi--Yau manifolds in low dimension}
We first prove a nonexistence result for certain products. The theorem for
Calabi--Yau manifolds of complex dimension at most five then follows from
the Beauville--Bogomolov decomposition.

\begin{proposition}\label{prop:product}
Let \(Y\) be a closed connected spin six-manifold with \(b_3(Y)>0\).
Let \(S_1,\ldots,S_r\) be closed connected spin four-manifolds
with \(b_2(S_i)\ge3\), and let \(C_1,\ldots,C_q\) be closed oriented
surfaces of positive genus. Suppose that
\[
 M=Y\times\prod_{i=1}^r S_i\times\prod_{j=1}^q C_j
\]
has a real degree-two class of nonzero top power. Then \(M\)
admits no effective smooth \(G\)-action.
\end{proposition}

\begin{proof}
Choose \(\beta,\gamma\in H^3(Y;\mathbb R)\) with
\(\int_Y\beta\gamma\ne0\) by Poincar\'e duality. On each \(S_i\)
choose \(h_i\) by Lemma~\ref{lem:surface-weight}, and on \(C_j\)
choose one-classes \(a_j,b_j\) with \(\int_{C_j}a_jb_j=1\).
The pullbacks of these classes to \(M\) have lifts by
Lemma~\ref{lem:lifts}. Their ordinary product
\[
                   B=\beta\gamma\prod_i h_i^2\prod_j a_jb_j
\]
has nonzero integral. Suppose the action is effective. A component
\(F\) of \(M^T\) is a proper submanifold. If \(F\subset M^G\), the
restriction of each lift factors through \(H^*(F\times BG)\). Since
each individual lift has degree at most three, each restricts to
an ordinary class. Their product is zero by dimension.

If \(F\) meets the complement of \(M^G\), then
\(\dim_{\mathbb R}F\le4r+2q\) by Lemma~\ref{lem:codim}.
The lifted \(h_i^2\) and \(a_jb_j\) have ordinary degree
\(4r+2q\) in total on \(F\). Each lifted three-class contributes
ordinary degree at least one because \(t\) has even degree.
The product again vanishes. Circle localization \cite{AB} now gives
\(\int_M B=0\), also covering the case of an empty fixed set.
\end{proof}
\begin{theorem}\label{thm:low}
Let \(X\) be a connected compact K\"ahler manifold with
\(c_1(X)=0\) in \(H^2(X;\mathbb R)\). In complex dimension at most
five there is no effective smooth \(G\)-action.
\end{theorem}

\begin{proof}
On a Beauville--Bogomolov finite \'etale cover \cite{Beauville,Yau},
\(X\) has the form \(A\times N\), with \(A\) a complex torus and
\(N\) a product of simply connected irreducible Ricci-flat factors.
The action lifts to any connected cover because \(G\) is simply
connected, and the lifted action is effective if the original
one is effective. When the factors of \(N\) all have even complex
dimension, their \(\widehat A\)-genera are \(2\) for
\(\mathrm{SU}(d)\) and \(s+1\) for \(\mathrm{Sp}(s)\). The product
has nonzero complex Dirac index, and thus nonzero real index.
Lemma~\ref{lem:torus} treats this case and the case \(N\) is a point.

An odd-dimensional factor has complex dimension three or five.
In dimension three, its holomorphic volume form gives \(b_3>0\).
The other factors can only be a K3 surface, a torus, or a point.
A complex torus is a product of two-dimensional tori as a smooth
manifold. The product is K\"ahler, so Proposition~\ref{prop:product}
applies. A factor of complex dimension five exhausts the available
dimension and has full holonomy \(\mathrm{SU}(5)\). Theorem~\ref{thm:index}
finishes the proof.
\end{proof}

In complex dimension six the decomposition leaves one further case,
a product of two simply connected Calabi--Yau threefolds on a finite
cover. A fivefold of holonomy \(\mathrm{SU}(5)\) times an elliptic
curve is covered by Lemma~\ref{lem:torus}. For irreducible manifolds of
full special unitary holonomy, the first complex dimension not covered by
Theorems~\ref{thm:index} and~\ref{thm:low} is seven.

\subsection{Threefolds with ample canonical bundle}
We now turn to threefolds with ample canonical bundle. The argument has two
ingredients. The first is a bound on the Albanese dimension, which holds in
all dimensions. The second is a bound on the third Betti number of a
six-manifold with an effective $\mathrm{SU}(2)$ action.

\begin{proposition}\label{prop:alb}
Let $X$ be a compact connected K\"ahler manifold of complex dimension $n$.
If $G$ acts effectively on $X$, its Albanese image has complex dimension
at most $n-2$.
\end{proposition}
\begin{proof}
Every positive-dimensional closed subgroup of $G$ contains its central
involution. If the principal stabilizer contained that element, the
element would fix the dense principal stratum and hence $X$.
Thus the principal orbit dimension is three. Average a real closed
one-form over $G$. Its cohomology class stays unchanged, and contraction
of the averaged form with each fundamental vector field is constant by
Cartan's formula. These constants vanish on Lie brackets by invariance
and therefore vanish on $\mathfrak{su}(2)$. On the principal stratum
each averaged form thus lies in an annihilator of dimension $2n-3$.
Any cup product of more than $2n-3$ one-classes vanishes on $X$, since
the wedge of the averaged forms vanishes on a dense open set. If the
Albanese image has dimension $a$, a choice of $a$ invariant holomorphic
one-forms on the Albanese torus pulls back to forms with generically
nonzero wedge. Their real and imaginary parts give a nonzero product
of $2a$ one-classes, as is seen by pairing with a K\"ahler class to
power $n-a$. Thus $2a\le 2n-3$.
\end{proof}

Write $b_j(M)=\dim_{\Q} H^j(M;\Q)$. The mod-two reduction of an
integral class will be denoted by a bar.

\begin{proposition}\label{prop:ample-six}
Let $M$ be a closed connected oriented six-manifold. Suppose that
$h\in H^2(M;\Z)$ satisfies $\bar h=w_2(TM)$ and
$\langle h^3,[M]\rangle\ne0$. If $M$ admits an effective smooth
$\mathrm{SU}(2)$-action, then $b_3(M)\le 2b_1(M)$. If $M$ is spin, then
$b_3(M)=0$.
\end{proposition}

\begin{proof}
Put $G=\mathrm{SU}(2)$ and let $T$ be its diagonal circle.
Since $BG$ has trivial cohomology in degrees one through three
over $\Z$ and $\Z/2$, the Borel fibration gives a unique integral lift
$H$ of $h$ and $\bar H=w_2^G(TM)$. By Lemma~\ref{lem:lifts}, every
ordinary rational three-class lifts. The lift is unique because
positive base degrees start at four. In total degree five the only terms on the second
page have bidegrees $(0,5)$ and $(4,1)$. Consequently
\[
 \dim_{\Q} H_G^5(M;\Q)\le b_5(M)+b_1(M)=2b_1(M).
\]

Choose a $G$-invariant metric. At each point of $M^T$ the central
involution acts nontrivially on the tangent space. Indeed an isometry
of a connected manifold fixing a point with identity derivative is
the identity. Thus at least one normal rotation plane has odd
$T$-weight. If a component $F$ of $M^T$ contains a point outside
$M^G$, the $G$-orbit at that point supplies a further plane of weight
two, the root plane. Hence $\dim F\le2$. A component contained in
$M^G$ also has dimension at most two, since a real representation of
$G$ on which the center acts nontrivially has dimension at least four.
For example, every homomorphism from $G$ into $\mathrm{SO}(3)$ kills
the center.

Write $H|_{F\times BT}=h|_F+a_Ft$, where $t$ generates $H^2(BT;\Z)$.
Reduction modulo two at a point gives
\[
 a_F\equiv\sum_j m_j\pmod 2
\]
for the normal rotation weights $m_j$. If $a_F$ is even and $F$
contains a point outside $M^G$, there are at least two odd rotation
planes as well as the root plane. Such an $F$ is a point.
If $M$ is spin, then $w_2^G(TM)=0$ by uniqueness of its lift,
so this conclusion applies to every $F$ meeting $M\setminus M^G$.

Suppose $b_3>2b_1$. Multiplication by $H$ on $H_G^3(M;\Q)$
has a nonzero kernel. Take a member $\widetilde b$ of this kernel
and choose a lift $\widetilde c$ of a Poincar\'e dual partner of
$b=\widetilde b|_M$. If $a_F\ne0$, the restriction of $H$ is
invertible after inverting $t$ because $h|_F$ is nilpotent. Thus
$\widetilde b|_F=0$ in localized cohomology. At a point of $M^T$
every degree-three class restricts to zero. On a component contained
in $M^G$ the restriction factors through $H^3(F\times BG;\Q)
=H^3(F;\Q)=0$. These cases exhaust $M^T$. Circle localization
\cite{AB} now gives $\langle bc,[M]\rangle=0$, a contradiction.
In the spin case the same argument applies to any nonzero three-class
and its dual, since each component is a point or is contained in $M^G$.
\end{proof}
\begin{theorem}\label{thm:ample-threefold}
Let $X$ be a compact connected K\"ahler threefold with ample canonical
bundle. An effective smooth $\mathrm{SU}(2)$-action on $X$ is excluded whenever
at least one of the conditions
\[
 w_2(TX)=0,\qquad b_3(X)>2b_1(X),\qquad
 q(X):=h^{1,0}(X)\le1
\]
holds.
\end{theorem}

\begin{proof}
Put $k=c_1(K_X)$. Then $k$ is a K\"ahler class and
$\bar k=w_2(TX)$. The Miyaoka--Yau inequality for the negative
K\"ahler--Einstein metric \cite[Remark~(iii)]{YauMY} and Riemann--Roch give
\[
 8\langle k c_2(X),[X]\rangle\ge3\langle k^3,[X]\rangle>0,
 \qquad
 \chi(X,\mathcal O_X)=-\tfrac1{24}\langle k c_2(X),[X]\rangle<0 .
\]
If $q=0$, it follows that $h^{3,0}=1+h^{2,0}-\chi(X,\mathcal O_X)>0$.
If $q>0$, cup product with $k$ injects $H^1(X;\Q)$ into $H^3(X;\Q)$
by hard Lefschetz. Thus $b_3(X)>0$ in either case.
Proposition~\ref{prop:ample-six} proves the spin case, the numerical
case, and the case $q=0$.

Suppose now that $q=1$ and that an effective action exists. By Proposition~\ref{prop:alb}, the Albanese dimension of every connected
finite \'etale cover carrying the lifted action is at most one.

The Albanese map of $X$ has elliptic target. Its Stein factorization
gives a map $f:X\to E$ with connected fibers onto a curve of genus
one. Indeed, $E$ maps finitely onto an elliptic curve and its
holomorphic differentials pull back injectively to $X$.
For an isogeny $E_d\to E$ of degree $d$ let
$X_d=X\times_E E_d$. The map $X_d\to E_d$ has connected fibers. It is proper and surjective, so a separation of $X_d$
would give a separation of $E_d$ into two disjoint closed images.
Thus $X_d$ is connected. By base change, $X_d\to X$ is a finite \'etale cover of degree $d$.
The action of the simply connected group $G$ lifts to this cover by
path lifting. The lift is effective because an element acting trivially
on $X_d$ acts trivially on $X$.

Let $C_d$ be the Stein factor of the Albanese map of $X_d$.
Its Albanese image has dimension one by the preceding argument
and the map to $E_d$. The latter factors through $C_d$ by the
universal property of the Albanese torus. The finite map
$C_d\to E_d$ has degree one, since $X_d\to E_d$ has connected
fibers. Hence $C_d\simeq E_d$. All holomorphic one-forms on $X_d$
come from its Albanese torus and therefore from $C_d$, so $q(X_d)=1$.
Riemann--Roch on the \'etale cover gives
$\chi(X_d,\mathcal O_{X_d})=d\chi(X,\mathcal O_X)$. Consequently
\[
 h^{3,0}(X_d)=h^{2,0}(X_d)-d\chi(X,\mathcal O_X).
\]
The right side grows without bound, while $b_1(X_d)=2$. This
contradicts $b_3(X_d)\le2b_1(X_d)$ for large $d$.
\end{proof}
\begin{proposition}\label{prop:pencil-fiber}
Suppose that a canonically polarized threefold $X$ of irregularity
$q\geq2$ admits an effective smooth $\mathrm{SU}(2)$-action. Let $f:X\to C$ be
the Stein factorization of its Albanese map and $S$ a smooth general
fiber. Then $C$ has genus $q$, $q(S)=p_g(S)=0$, and
\[
 (b_2(S),K_S^2,c_2[S])\in\{(1,9,3),(2,8,4)\}.
\]
\end{proposition}

\begin{proof}
The Albanese image is a curve. Every holomorphic one-form on $X$
comes from its Albanese torus and hence from $C$. Thus $g(C)=q$.
For a connected unramified cover $C'\to C$ of degree $d$, set
$X'=X\times_C C'$ and $g'=g(C')=1+d(q-1)$. The action lifts to $X'$
since $\mathrm{SU}(2)$ is simply connected. The map $f':X'\to C'$ has connected
fibers. The Abel--Jacobi map composed with $f'$ factors through the
Albanese of $X'$, whose image again has dimension one. Its Stein
curve therefore maps finitely to $C'$. Connectedness of the fibers
of $f'$ makes this finite map an isomorphism. Hence $b_1(X')=2g'$.

Put $r=b_2(S)$. On the smooth locus $j:U\hookrightarrow C'$ of
$f'$, the sheaf $\mathcal F=R^2 f'_*\Q$ restricts to a local system
$L$ of rank $r$. The kernel and cokernel of $\mathcal F\to j_*L$
are supported at finitely many points, so $H^1(C',\mathcal F)$
surjects onto $H^1(C',j_*L)$. For $p\in C'\setminus U$, let
$r_p$ be the dimension of the subspace fixed by local monodromy.
This is the dimension of $(j_*L)_p$. Additivity of Euler
characteristic gives
\[
 \chi(C',j_*L)=(2-2g')r-\sum_{p\in C'\setminus U}(r-r_p)
 \le (2-2g')r .
\]
Hence $\dim H^1(C',j_*L)\ge (2g'-2)r$. In the Leray spectral sequence,
$E_2^{1,2}=H^1(C',\mathcal F)$ survives since $C'$ has real
dimension two. The threefold Betti bound now gives
\[
 (2g'-2)r\leq b_3(X')\leq2b_1(X')=4g'.
\]
Taking covers of arbitrarily large degree yields $r\leq2$.
Adjunction makes $K_S$ ample. Hodge decomposition gives
$r\geq1+2p_g(S)$, and the surface Miyaoka--Yau inequality gives
$0<c_2[S]=2-4q(S)+r$. Thus $p_g(S)=q(S)=0$. Noether's formula
$K_S^2+c_2[S]=12\chi(\mathcal O_S)=12$ gives the two triples.
\end{proof}

In the first case $K_S^2=3c_2[S]$. Since $K_S$ is ample, the equality
case of the Miyaoka--Yau inequality identifies $S$ as a compact quotient
of the complex two-ball \cite{YauMY}. It has the Betti numbers of
$\PP^2$, since $q(S)=0$ and $b_2(S)=1$. Thus $S$ is a fake projective
plane. In the second case $q(S)=p_g(S)=0$, $K_S^2=8$, and $c_2[S]=4$,
the numerical invariants of a fake quadric.

\subsection{Threefold products}\label{sec:ample-threefolds}
We now show that every compact connected Lie group acting
effectively on a product $X^a\times X_-^b$ is a torus. The semifree
circle actions on the factors give the lower bound
$r(X^a\times X_-^b)\ge a+b$.

\begin{theorem}\label{thm:example-products}
Let $X,X_-$ be the threefolds of Theorem~\ref{thm:examples}, and let
$M=X^a\times X_-^b$ with $a,b\ge0$ and $a+b>0$. Every effective
smooth action of a compact connected Lie group on $M$ is by a torus.
The product of the circle actions in Theorem~\ref{thm:examples}
realizes an effective torus of dimension $a+b$.
\end{theorem}

\begin{proof}
It suffices to prove that $G=\mathrm{SU}(2)$ acts trivially, by the
root subgroup argument in the introduction. Work over $\R$ and let $T$
be the diagonal circle in $G$. For each factor $Y$ write $H_Y,J_Y$
for the restrictions of its two hyperplane classes, also viewed by
pullback as classes on $M$. Formula~\eqref{eq:moments} gives
\[
                    H_Y^2+(H_Y-J_Y)^2=0\quad\text{in }H^4(Y).
\]
Indeed its pairings with $H_Y$ and $J_Y$ are respectively
$s(2-8+6)=0$ and $s(8-12+4)=0$, and these two classes span $H^2(Y)$.
We will show that both lifted classes have weight zero on every
component of $M^T$.

Fix $Y$. Since $b_3(Y)>0$, take classes $\beta,\gamma\in H^3(Y)$
with $\int_Y\beta\gamma\ne0$. Their pullbacks and the hyperplane classes
have $G$-equivariant lifts by Lemma~\ref{lem:lifts}. As $H^1(M)=0$
and the first positive degree of $H^*(BG)$ is four, the Borel spectral
sequence gives an injection $H_G^5(M)\to H^5(M)$. Poincar\'e duality
gives $H^5(Y)=0$. Consequently
\[
        \widetilde H_Y\widetilde\beta
             =\widetilde J_Y\widetilde\beta=0
            \quad\text{in }H_G^5(M).
\]
Here and below tildes denote lifts of the pullbacks to the product.
The class
$\widetilde\beta\,\widetilde\gamma\prod_{Z\ne Y}\widetilde H_Z^3$,
with $Z$ running over the other factor positions, has nonzero integral.
By circle localization there is a component $F_0$ on which
$\widetilde\beta$ survives after inverting $t$. A lifted degree-two
class of nonzero weight on $F_0$ is invertible there after localization,
since its ordinary part is nilpotent. The displayed products therefore
force the weights of $\widetilde H_Y,\widetilde J_Y$ at $F_0$ to vanish.

By the degree-four kernel assertion of Lemma~\ref{lem:lifts}, for a
constant $c_Y$ one has
\[
      \widetilde H_Y^2+(\widetilde H_Y-\widetilde J_Y)^2=c_Y\pi^*u.
\]
Evaluating at a point of $F_0$ gives $c_Y=0$. At any other fixed point,
the two real weights $h,j$ thus satisfy $h^2+(h-j)^2=0$ and hence
$h=j=0$. Repeating the argument for each factor, we see that on
every fixed component the product $\prod_Y\widetilde H_Y^3$
restricts to a class of ordinary degree $\dim_{\R}M$. If $G$ acted
nontrivially, so would $T$, and each fixed component would have
smaller dimension. Localization would then give
$\int_M\prod_Y H_Y^3=0$, whereas it is the product of the positive
numbers $\int_Y H_Y^3$. This proves triviality of the $G$ action.
The product torus acts effectively because its action on each
separate factor has trivial kernel.
\end{proof}
The localization argument also applies to products whose factors are
four-manifolds and curves.
\begin{proposition}\label{prop:surface-product}
Every smooth $G$ action on a product of closed connected oriented
four-manifolds of second Betti number at least three and curves of
positive genus is trivial.
\end{proposition}
\begin{proof}
If there are no $T$-fixed points, localization already gives a
contradiction by lifting a top product as below. Otherwise let
$Q$ be the intersection form of a four-manifold factor.
By Lemma~\ref{lem:surface-weight} there is a class $h$ with
$Q(h,h)\ne0$ whose degree-two lift has weight zero on every
fixed component. The degree-one and degree-two lifts invoked here
exist on the product regardless of the action, by the vanishing of
$H^i(BG)$ for $1\le i\le3$.
Choose such an $h$ separately on each four-manifold. The product
of their squares and a dual pair of one-classes on each curve has
nonzero integral. On any $T$-fixed component the lifted one-classes
and the chosen $h$ restrict to ordinary classes. If $G$ acts
nontrivially, so does $T$, and the product vanishes on each proper
fixed component by degree. The fixed point formula \cite{AB} contradicts
the nonzero integral, also when the fixed set is empty.
\end{proof}
\begin{proposition}\label{prop:products}
Let $Y$ be a spin compact K\"ahler threefold with ample canonical
bundle, and let $S_i$ be spin projective surfaces with ample
canonical bundle and $b_2(S_i)\ge3$. Then
$Y\times S_1\times\cdots\times S_r$ admits no effective smooth
$G$ action.
\end{proposition}
\begin{proof}
The threefold has $b_3(Y)>0$ by the proof of
Theorem~\ref{thm:ample-threefold}. Apply Proposition~\ref{prop:product}.
\end{proof}
For example, the threefold $X_-$ of Theorem~\ref{thm:examples}
has $K_{X_-}=\mathcal O(10,6)|_{X_-}$ and is spin. Take the other
factors to be smooth sextic surfaces in $\PP^3$. They have
$K_{S_i}=\mathcal O(2)|_{S_i}$ and
$b_2(S_i)=6(6^2-4\cdot6+6)-2=106$.
For even complex dimension at least four, products of smooth quintic
surfaces satisfy Proposition~\ref{prop:surface-product}, since a
quintic surface has $b_2=5(5^2-4\cdot5+6)-2=53$.
\appendix
\section{Construction of the threefold examples}\label{app:construction}
\subsection{Proof of Theorem~\ref{thm:examples}}
The construction starts with a link of surfaces in the intended orbit
space $S^5$. Its linking numbers determine the cup product and the
first Pontryagin pairing of a six-manifold. An integral change of basis
then identifies this manifold by Wall's classification.

\subsubsection{The invariants of the threefolds}\label{sec:threefolds}

In this subsection let $T$ stand for either $X$ or $X_-$. Write $H,J$ for the hyperplane
classes of the first and second factors, also for their restrictions
to $T$. The line bundle $\OO(1,1)$ is very ample. Bertini's theorem,
applied four times, gives a smooth threefold.

The canonical bundles
of the two ambient products are $\OO(-4,-4)$ and $\OO(6,2)$,
respectively. Adjunction thus gives
\[
 K_X=\OO_X,\qquad K_{X_-}=\OO(10,6)|_{X_-}.
\]
In particular $c_1(T)$ is even in either case, so $w_2(T)=0$.

The Lefschetz hyperplane theorem gives isomorphisms on $\pi_1$ and
$\pi_2$ at each section, including the last, which has complex dimension
three. Applying the same theorem to the hypersurface factors gives
$\pi_1(T)=0$ and $\pi_2(T)=\Z^2$. Hurewicz identifies the second
homotopy and homology groups. The classes $H,J$ form the dual
integral basis in degree two.

We shall use the following consequence of duality twice. In a closed
oriented simply connected six-manifold with free $H_2$, the universal
coefficient theorem gives $H^3=\operatorname{Hom}(H_3,\Z)$.
Poincar\'e duality then gives $H_3\cong H^3$, so $H_3$ is free as
well. The remaining groups follow from $H_4\cong H^2$ and
$H_5\cong H^1=0$. For either threefold the Euler characteristic is
therefore $6-b_3$.

Every K\"ahler class on $X$ contains a Ricci-flat metric \cite{Yau}.
The Beauville--Bogomolov decomposition has no torus factor, since $X$
is simply connected \cite{Beauville}. All its irreducible factors
have complex dimension at least two. In dimension three this leaves
a single factor of holonomy $\SU(3)$.

For the intersection numbers, the class of $T$ in the ambient product
is $(H+J)^4$. Of the monomials of degree seven in $H,J$, only $H^3J^4$
has nonzero integral. Its integral $s$ is the product of the degrees
of the factors, namely $2$ for $X$ and $88$ for $X_-$. Thus
\begin{equation}\label{eq:moments}
 \int_T H^{3-i}J^i=s\binom{4}{i}\qquad(0\le i\le3).
\end{equation}
The Euler sequence on projective space and the normal sequences for
the hypersurfaces and the four divisors give
\begin{equation}\label{eq:total}
 c(TX)=\frac{(1+H)^4(1+J)^6}{(1+2J)(1+H+J)^4},
 \qquad
 c(TX_-)=\frac{(1+H)^5(1+J)^6}{(1+11H)(1+8J)(1+H+J)^4}.
\end{equation}
Write either expression as $\prod_\alpha(1+D_\alpha)^{e_\alpha}$
and put $P_k=\sum_\alpha e_\alpha D_\alpha^k$. Newton's identities give
\begin{equation}\label{eq:newton}
 c_1=P_1,\quad 2c_2=P_1^2-P_2,\quad
 6c_3=P_1^3-3P_1P_2+2P_3,\quad p_1=P_2.
\end{equation}
On $X$ the power sums are $P_k=4H^k+6J^k-(2J)^k-4(H+J)^k$.
On $X_-$ they are $P_k=5H^k+6J^k-(11H)^k-(8J)^k-4(H+J)^k$.
Substitution in \eqref{eq:newton} gives
\[
\begin{aligned}
 c_2(X)&=4HJ+J^2, &
 p_1(X)&=-8HJ-2J^2,\\
 c_2(X_-)&=110H^2+64HJ+49J^2, &
 p_1(X_-)&=-120H^2-8HJ-62J^2.
\end{aligned}
\]
The terms of degree six are
\[
\begin{aligned}
 c_3(X)&=-4H^2J-4HJ^2-2J^3,\\
 c_3(X_-)&=-1210H^3-704H^2J-518HJ^2-392J^3.
\end{aligned}
\]
Integrating by \eqref{eq:moments} gives
\[
\begin{aligned}
 \chi(X)&=-2(4\cdot4+4\cdot6+2\cdot4)=-96,& b_3(X)&=102,\\
 \chi(X_-)&=-88(1210+704\cdot4+518\cdot6+392\cdot4)=-765776,
 & b_3(X_-)&=765782.
\end{aligned}
\]
For later use, integrating $p_1H$ and $p_1J$ by the same rule gives
$(-88,-112)$ on $X$ and $(-46112,-68288)$ on $X_-$.

\subsubsection{The circle manifold of a surface link}\label{sec:link}

Let $F=F_1\sqcup F_2\sqcup F_3$ be an oriented surface link in the
oriented $5$-sphere, with each $F_i$ connected. Its normal bundles are
trivial. Indeed, $TS^5$ is stably trivial, so the oriented normal
$3$-plane bundle of $F_i$ has second Stiefel--Whitney class
$w_2(TF_i)=e(TF_i)\bmod 2=0$.

Over a surface this class classifies
oriented $3$-plane bundles. Choose oriented framings. Removing the open
tubes leaves a compact $5$-manifold $W$ with boundary components
$F_j\times S^2$. Orient the meridians $S^2$ as boundaries of the
normal disks.

By Alexander duality $H_2(W;\Z)$ is freely generated by the three
meridians. Write $m_i\in H^2(W;\Z)$ for the dual classes. Here
$H_1(W)=0$, since a disk spanning a loop may be moved off $F$ by
general position and $S^5\setminus F$ retracts onto $W$.

Let $\eta_j$ denote the positive generator
of $H^2(F_j;\Z)$, and $h$ that of $H^2(S^2;\Z)$. In the $j$th
boundary component the K\"unneth formula gives
\begin{equation}\label{eq:meridians}
 m_i|_{F_j\times S^2}=\delta_{ij}h+\ell_{ji}\eta_j .
\end{equation}
For $i\ne j$ the coefficient $\ell_{ji}$ is the linking number of
$F_j$ with $F_i$, with sign fixed by evaluating $m_i$ on a constant
push-off of $F_j$. Each boundary component has the negative of its
product orientation, since the outward normal to $W$ points into the
deleted tube. The class $m_i m_j$ extends over $W$, so its integral over
$\partial W$ is zero. Formula \eqref{eq:meridians} gives
$0=-(\ell_{ij}+\ell_{ji})$. In particular $\ell_{ii}=0$.

Take a complex line bundle $\lambda$ on $W$ with
$c_1(\lambda)=e=-m_1-m_2-m_3$, and let $P$ be its unit circle bundle.
For each $j$ choose a line bundle $L_j$ on $F_j$ of degree
\[
 d_j=-\sum_i\ell_{ji}.
\]
We attach to $P$ the unit disk bundle $D(L_j\oplus L_j)$, with circle
action $u(v_1,v_2)=(uv_1,uv_2)$. To see the attaching map, identify
the oriented meridian with $\PP^1$. Projectivizing $L_j\otimes\CC^2$
gives $F_j\times\PP^1$, and its tautological line is
$L_j\boxtimes\OO_{\PP^1}(-1)$. Its unit circle bundle is precisely
$S(L_j\oplus L_j)$. The Chern class $d_j\eta_j-h$ agrees with the
restriction of $e$ by \eqref{eq:meridians}. Classification of circle
bundles therefore supplies an equivariant boundary identification
covering the identity. Use collars to perform the smooth gluing, and
call the resulting closed six-manifold $M$. This is a special case
of the construction of Levine \cite[Part~I, \S2, Theorem~(b)]{Levine}.

Only the zero sections are fixed. Everywhere else scalar multiplication
is free. The quotient of a normal $4$-disk is the cone on $\PP^1$,
a $3$-disk. Scalar transition functions act trivially on this quotient,
so the quotient disk bundles refill the original tubes $F_j\times D^3$.
Hence $M/S^1$ is homeomorphic to $S^5$.

Orient the free part of $M$ by the base followed by the positive circle
direction. At $(r,0)\in\CC^2$ a positive normal frame consists of the
outward radial vector, the positive circle vector, and a positive pair
from the chart $z_2/z_1$ on $\PP^1$. Moving the circle vector past
that pair leaves the orientation unchanged. The complex orientations of
the normal bundles thus induce the prescribed orientations on all
three zero sections.

\begin{proposition}\label{prop:groups}
The manifold $M$ is simply connected and spin. Its integral homology
is free, $H_2(M)=\Z^2$, and $b_3(M)=2\sum_j g(F_j)$.
\end{proposition}

\begin{proof}
The exterior $W$ is simply connected by the disk argument above, so
$\pi_2(W)=H_2(W)=\Z^3$. The boundary homomorphism in the homotopy
sequence of $S^1\to P\to W$ evaluates $e$, up to sign, on the three
meridians. Each evaluation is $-1$ for the chosen $e$. Its kernel is
$\Z^2$ and its cokernel is zero. Thus $\pi_2(P)=\Z^2$ and
$\pi_1(P)=0$. The punctured disk bundles retract onto their sphere
bundles. Consequently $M\setminus F$ retracts onto $P$, and its
inclusion in $M$ induces isomorphisms on $\pi_1$ and $\pi_2$.
Indeed, a map of a sphere of dimension at most two, and a homotopy of
such maps, can be made disjoint from a submanifold of codimension four.
Hurewicz and the duality argument in \S\ref{sec:threefolds}
now give the homology assertions apart from the rank in degree three.

On $P$, the tangent bundle is the pullback of $TW$ plus a trivial
vertical line. Since $TW\oplus\mathbf R$ is trivial, $w_2(M)$
restricts to zero on $P$. By excision and the Thom isomorphism,
$H^k(M,P;\Z/2)=0$ for $k<4$, so $w_2(M)=0$.
Finally, both $P$ and its boundary fiber over finite complexes with
fiber $S^1$ and have Euler characteristic zero. Additivity under
gluing gives
\[
 6-b_3(M)=\chi(M)=\sum_j\chi(F_j)=6-2\sum_j g(F_j).
\]
\end{proof}


For a closed oriented six-manifold, write $\int w^3$ for the cubic
form on $H^2$ and $\int p_1w$ for the first Pontryagin pairing.
For the link construction both forms have a common set of coefficients.

\begin{proposition}\label{prop:forms}
Identify $H^2(M;\Z)$ with $\Z^3/\Z(1,1,1)$ by means of the meridian
classes. If $w$ is represented by $(w_1,w_2,w_3)$, then
\begin{equation}\label{eq:forms}
 \int_M w^3=-\sum_{j<i}\ell_{ji}(w_j-w_i)^3,\qquad
 \int_M p_1(M)w=-4\sum_{j<i}\ell_{ji}(w_j-w_i).
\end{equation}
\end{proposition}

\begin{proof}
The ordinary and equivariant Thom isomorphisms for the normal
$4$-plane bundles give, in degree two,
\[
 H^2(M;\Z)\cong H^2(P;\Z),\qquad
 H^2_{S^1}(M;\Z)\cong H^2_{S^1}(P;\Z)\cong H^2(W;\Z).
\]
For both restrictions the relative groups vanish in degrees two and
three. The last isomorphism uses the freeness of the action on $P$.
Under these identifications, forgetting the action amounts to pulling
back to $P$. The Gysin sequence, with $H^1(W)=0$, identifies this
pullback with the quotient of $H^2(W)$ by $\Z e$. Thus
$\widetilde w=\sum_i w_i m_i$ is an equivariant lift of $w$.

Let $t\in H^2(BS^1;\Z)$ be the first Chern class of the weight-one
representation. Over the free part it represents $-e$. Indeed the
diagonal quotient of $P\times\CC$ is $\lambda^\vee$ by
$[p,z]\mapsto zp^\vee$, where $p^\vee(p)=1$. On the $j$th boundary
we therefore have $t=h-d_j\eta_j$. An equivariant class on $F_j$
in degree two has the form $a t+b\eta_j$. Comparing its restriction
to the boundary with \eqref{eq:meridians} gives
\[
 \widetilde w|_{F_j}=w_jt+b_j\eta_j,\qquad
 b_j=\sum_i w_i\ell_{ji}+w_jd_j=\sum_i\ell_{ji}(w_i-w_j).
\]
Both equivariant Chern roots of the normal bundle are
$t+d_j\eta_j$. Its Euler class is their product, and its first
Pontryagin class is the sum of their squares. The tangent term
$p_1(TF_j)$ vanishes for dimensional reasons, as the action on $F_j$
is trivial.

Apply the equivariant integration formula \cite[\S3, (3.8)]{AB} and use
$\eta_j^2=0$. At $F_j$ the quotient for the cubic is
\[
 \frac{(w_jt+b_j\eta_j)^3}{(t+d_j\eta_j)^2}
 = w_j^3t+(3w_j^2b_j-2w_j^3d_j)\eta_j.
\]
Only the coefficient of $\eta_j$ survives integration. For an ordered
pair $(j,i)$ this coefficient contains
$\ell_{ji}(3w_j^2w_i-w_j^3)$. Adding the term with indices reversed
gives $-\ell_{ji}(w_j-w_i)^3$. For $p_1\widetilde w$ the normal
Euler class cancels, leaving $2(w_jt+b_j\eta_j)$. Adding $2b_j$
over $j$ and pairing terms in the same order gives the second
formula in \eqref{eq:forms}.
\end{proof}

\subsubsection{Identification of the smooth manifolds}\label{sec:matching}
The goal of this subsection is to show that the six-manifold $M$ of
\S\ref{sec:link} is diffeomorphic to $T=X$ or $T=X_-$ for a suitable choice of
linking numbers. The argument has three parts. We first write the two forms of $M$
in terms of the linking numbers $\ell_{ij}$. We then write the same two forms of $T$
in terms of an integral basis of $H^2(T;\Z)$. Finally we choose the linking numbers
so that the two descriptions agree, and apply Wall's classification.

We begin with the forms of $M$. Every class in $H^2(M;\Z)\cong\Z^3/\Z(1,1,1)$ has a representative $(x,y,0)$,
obtained by subtracting $w_3$ from all three entries. Substituting
$(w_1,w_2,w_3)=(x,y,0)$ into Proposition~\ref{prop:forms}, and keeping only the
pairs $j<i$, which are $(1,2)$, $(1,3)$ and $(2,3)$, gives
\begin{equation}\label{eq:link-basis}
 \int_M w^3=-\ell_{12}(x-y)^3-\ell_{13}x^3-\ell_{23}y^3,\quad
 \int_M p_1(M)\,w=-4\bigl[\ell_{12}(x-y)+\ell_{13}x+\ell_{23}y\bigr].
\end{equation}

Turning to $T$, let $A,B$ be an integral basis of $H^2(T;\Z)$, and put
\[
 a=\int_T A^3,\; b=\int_T A^2B,\; c=\int_T AB^2,\;
 d=\int_T B^3,\; \pi_A=\int_T p_1(T)A,\; \pi_B=\int_T p_1(T)B.
\]
For a class $z=xA+yB$ we then have
\begin{equation}\label{eq:threefold-basis}
 \int_T z^3=ax^3+3b\,x^2y+3c\,xy^2+dy^3,\qquad
 \int_T p_1(T)\,z=\pi_Ax+\pi_By.
\end{equation}

We now compare the two descriptions. Expanding the cubic in
\eqref{eq:link-basis} gives
\[
 \int_M w^3=-(\ell_{12}+\ell_{13})x^3+3\ell_{12}x^2y
     -3\ell_{12}xy^2+(\ell_{12}-\ell_{23})\,y^3.
\]
Comparing the coefficients of $x^3$, $x^2y$, $xy^2$, $y^3$ with
\eqref{eq:threefold-basis}, the cubic forms agree if and only if
\begin{equation}\label{eq:test}
 c=-b,\qquad \ell_{12}=b,\qquad \ell_{13}=-a-b,\qquad\ell_{23}=b-d.
\end{equation}
For the linear form, the same substitutions give
\[
 -4\bigl[(\ell_{12}+\ell_{13})x+(\ell_{23}-\ell_{12})y\bigr]=4a\,x+4d\,y,
\]
because $\ell_{12}+\ell_{13}=-a$ and $\ell_{23}-\ell_{12}=-d$ by \eqref{eq:test}.
So the linear forms agree if and only if
\begin{equation}\label{eq:p1-match}
 \pi_A=4a,\qquad \pi_B=4d.
\end{equation}
Since $(A+B)^3=A^3+3A^2B+3AB^2+B^3$, conditions \eqref{eq:p1-match} together
with $c=-b$ are equivalent to the single check $4\int_T z^3=\int_T p_1(T)\,z$ for
$z=A,B,A+B$. This is the form in which the condition is verified below.

It remains to choose the bases. We take
\[
 (A,B)=(2H-J,H-J)\ \text{ on }X,\qquad
 (A,B)=(3H-2J,-10H+7J)\ \text{ on }X_- .
\]
Their determinants are $-1$ and $1$, so both are integral bases. To compute
$a,b,c,d$, use \eqref{eq:moments}. For $z=vH+wJ$ it gives
\[
 \int_T z^3=s\bigl(v^3+12v^2w+18vw^2+4w^3\bigr).
\]
For $z=xA+yB$ substitute $(v,w)=(2x+y,-x-y)$ on $X$, and
$(v,w)=(3x-10y,-2x+7y)$ on $X_-$, then read off the coefficients.
The linear data $\pi_A,\pi_B$ come from $\int_T p_1H$ and $\int_T p_1J$
computed in \S\ref{sec:threefolds}. For example
$\int_{X_-}p_1B=-10(-46112)+7(-68288)=-16896$. The results are
\[
\begin{array}{c|rrrr|rr}
 T & a & b & c & d & \pi_A & \pi_B\\ \hline
 X &-16&-4&4&6&-64&24\\
 X_- &-440&880&-880&-4224&-1760&-16896
\end{array}
\]
In both rows $c=-b$, $\pi_A=4a$ and $\pi_B=4d$. So \eqref{eq:test} and
\eqref{eq:p1-match} hold for the two bases, and the cubic and $p_1$-forms of
$M$ can be made to coincide with those of $T$.

Equation \eqref{eq:test} now determines the linking numbers from the
table above: $\ell_{12}=b$,
$\ell_{13}=-a-b$, $\ell_{23}=b-d$. The degrees are $d_j=-\sum_i\ell_{ji}$
as in \S\ref{sec:link}. The total genus must be $b_3(T)/2$, because
Proposition~\ref{prop:groups} gives $b_3(M)=2\sum_j g(F_j)$.
With $b_3(X)=102$ and $b_3(X_-)=765782$, the results are
\[
\begin{array}{c|rrr|rrr|r}
     &\ell_{12}&\ell_{13}&\ell_{23}& d_1&d_2&d_3&\sum_j g(F_j)\\ \hline
 X   &-4&20&-10&-16&6&10&51\\
 X_- &880&-440&5104&-440&-4224&4664&382891
\end{array}
\]
As a check, $d_1+d_2+d_3=0$ in both rows, because $\ell$ is antisymmetric.

These numbers have to be realized by a link. We need a surface link $F$ in
$S^5$ with the linking numbers above and with the total genus above. Take the two coordinate spheres in
$S^5\subset\R^3\oplus\R^3$. The complement of either retracts onto the other
by normalizing the nonzero coordinate, so the pair has linking number of
absolute value one. Reversing one orientation changes the sign. Place signed
copies of such pairs in disjoint balls, with one pair labelled $i,j$ for each
unit of $\ell_{ij}$, $i<j$. For each label, join its components by tubes along
disjoint arcs, following a tree. The result is a sphere for each label. Tubing
gives a bordism in the complement of the other labels, so the signed linking
numbers add. Finally, add the prescribed number of handles to each sphere
inside a small ball meeting only that sphere. This preserves all three
linking numbers and produces the required total genus.

We can now identify the manifolds. Let $\psi:\Z^2\to H^2(M;\Z)$ send $e_1$ and $e_2$ to the classes of $(1,0,0)$
and $(0,1,0)$. By \S\ref{sec:link}, $\psi$ is an isomorphism onto $H^2(M;\Z)$,
and it sends $(x,y)$ to the class $(x,y,0)$. Identify $H^2(M;\Z)$ with
$H^2(T;\Z)$ by $e_1\mapsto A$ and $e_2\mapsto B$. The comparison of coefficients above shows that the cubic
form and the $p_1$-pairing of $M$ agree with those of $T$ under this
identification. A symmetric trilinear form on a free module is determined by its
values on basis triples, so the full cup product on $H^2$ also agrees. The
manifolds $M$ and $T$ are both closed, simply connected and spin, with
torsion-free integral homology (Proposition~\ref{prop:groups} and
\S\ref{sec:threefolds}). Their third homology is free, with a unimodular
alternating intersection form that is determined by its rank. The ranks agree,
$b_3(M)=b_3(T)$, by the choice of genera. Wall's classification of such
six-manifolds \cite{Wall,WallCorr} therefore gives an orientation-preserving diffeomorphism
$\phi:M\to T$, where $M$ carries the orientation of \S\ref{sec:link} and $T$
its complex orientation.

Transport the action by $u\cdot q=\phi(u\cdot\phi^{-1}(q))$. Its fixed surfaces
are the images of the three zero sections. This proves
Theorem~\ref{thm:examples}. Distinct unordered triples of genera give inequivalent
actions, since an equivariant diffeomorphism identifies the fixed sets.

\section*{Use of artificial intelligence}
The authors used AI tools in drafting and refining the exposition and
in developing some of the mathematical results. They have reviewed the
text, verified the mathematical arguments, and take responsibility for
the final manuscript.

\end{document}